\documentclass[reqno, 11pt]{amsart}

\usepackage[utf8]{inputenc}
\usepackage[all]{xy}
\usepackage{enumerate}
\usepackage[english]{babel}
\usepackage{graphicx}
\usepackage{xcolor}

\definecolor{ao(english)}{rgb}{0.0, 0.5, 0.0}
\definecolor{blue(pigment)}{rgb}{0.2, 0.2, 0.6}
\definecolor{dodgerblue}{rgb}{0.12, 0.56, 1.0}
\usepackage[colorlinks=true, linkcolor=dodgerblue, citecolor=dodgerblue, urlcolor=purple]{hyperref}

\usepackage{setspace}
\usepackage{cancel}
\usepackage[left=2.5cm, right=2.5cm, bottom=2cm]{geometry}
\usepackage{parskip} 
\usepackage{amsmath, amssymb, amsthm, epsfig, mathtools}
\usepackage{empheq} 
\usepackage{latexsym}
\usepackage{url}
\usepackage{bbm}
\usepackage[nameinlink,noabbrev]{cleveref}
\usepackage[pagewise]{lineno}
\usepackage{comment}
\usepackage{tikz}
\usetikzlibrary{positioning,arrows.meta}
\usepackage{float} 

\def\today{\ifcase\month\or
  January\or February\or March\or April\or May\or June\or
  July\or August\or September\or October\or November\or December\fi
  \space\number\day, \number\year}

\newcommand{\mc}{\mathcal}
\newcommand{\A}{\mc{A}}

\newcommand{\R}{\mathbb{R}}

\newtheorem{theorem}{Theorem}[section]
\newtheorem{lemma}{Lemma}[section]
\newtheorem{proposition}{Proposition}[section]

\theoremstyle{definition}
\newtheorem{definition}{Definition}[section]

\theoremstyle{remark}
\newtheorem{remark}{Remark}[section]

\crefname{theorem}{Theorem}{Theorems}
\crefname{lemma}{Lemma}{Lemmas}
\crefname{proposition}{Proposition}{Propositions}
\crefname{corollary}{Corollary}{Corollaries}
\crefname{assumption}{Assumption}{Assumptions}
\crefname{definition}{Definition}{Definitions}
\crefname{example}{Example}{Examples}
\crefname{remark}{Remark}{Remarks}

\makeatletter
\def\subsection{\@startsection{subsection}{2}%
  \z@{.5\linespacing\@plus.7\linespacing}{.3\linespacing}%
  {\normalfont\bfseries}}
\makeatother

\begin{document}

\date{\today}

\title[Stabilization of a WE with BD and DBC]{Stabilization of a wave equation with boundary disturbance and dynamic boundary condition}

\author[R. Córdova]{Renata Córdova}
\author[P. Guzmán]{Patricio Guzmán}
\address{Departamento de Matemática, Universidad Técnica Federico Santa María, Valparaíso, Chile.}
\email{renata.cordova@usm.cl}
\email{patricio.guzmanm@usm.cl}

\author[H. Parada]{Hugo Parada}
\address{Université de Lorraine, CNRS, Inria, IECL, F-54000 Nancy, France.}
\email{hugo.parada@inria.fr}

\thanks{R. Córdova is funded by the Universidad Técnica Federico Santa María through the Programa de Incentivo a la Iniciación Científica (PIIC) and by ANID under the Beca de Magíster Nacional 2025. P. Guzm\'an received financial support from FONDECYT 11240290. H. Parada is currently supported by the Agence Nationale de la Recherche through the QuBiCCS project \url{https://doi.org/10.67599/ANR-24-CE40-3008}}

\begin{abstract}
We study the stabilization of the displacement of a cable in a simplified overhead crane model subjected to an unknown boundary disturbance. The cable is described by a one-dimensional wave equation with a dynamic boundary condition associated with a rigid load. We design a boundary feedback law using Lyapunov techniques and the multivalued sign operator. The feedback uses measurements at the controlled end and a known bound of the disturbance, and forces the energy of the closed-loop system to decay exponentially to zero. The resulting closed-loop system is a differential inclusion, whose well-posedness is established using the theory of maximal monotone operators. We prove the existence and uniqueness of strong and generalized solutions, and show that both types of solutions satisfy the same exponential decay estimate. 
\end{abstract}

\maketitle



\section{Introduction and main results}
\label{sec:intro}


We study the stabilization of the displacement $y=y(x,t)$ of a cable in a simplified overhead crane model. The cable has length $\ell$ and is suspended from a moving platform, while a rigid load of mass $M$ is attached to its lower end. The motion of the cable is described by a one-dimensional wave equation, and the motion of the load is included through a dynamic boundary condition. The control acts at the moving platform, where an unknown boundary disturbance is also present.

\begin{figure}[H]
    \centering
    \begin{tikzpicture}[x=1cm, y=1cm, >=latex]

        \draw[->, thick] (0,0) -- (0,-6.5) node[below] {$x$};
        \draw[->, thick] (0,0) -- (6.5,0) node[right] {$y$};

        \node[above left] at (0,0) {$O$};

        \coordinate (mcenter) at (3,0);

        \coordinate (Mattach) at (3.4,-5);

        \draw[line width=1pt]
            (mcenter)
            .. controls (3.8,-1.5) and (3.0,-3.5) ..
            (Mattach);

        \draw[thick, fill=white]
            (2.6,-5) rectangle (4.6,-6);

        \node at (3.6,-5.5) {$M$};

        \fill (mcenter) circle (2.2pt);
					\node[above] at (mcenter) {{\small $u(t)+d(t)$}};


        \node[below] at (1.5,0) {$y(0,t)$};

        \draw[<->, dashed, thick]
            (0,-2.5) -- (3.38,-2.5);
        \node[below] at (1.7,-2.5) {$y(x,t)$};

        \draw[<->, dashed, thick]
            (0,-5) -- (3.4,-5);
        \node[below] at (1.7,-5) {$y(\ell,t)$};

    \end{tikzpicture}
    \caption{\small Diagram of the simplified overhead crane model, adapted from \cite[Figure 1]{rao1993decay}.}
    \label{fig:grua}
\end{figure}
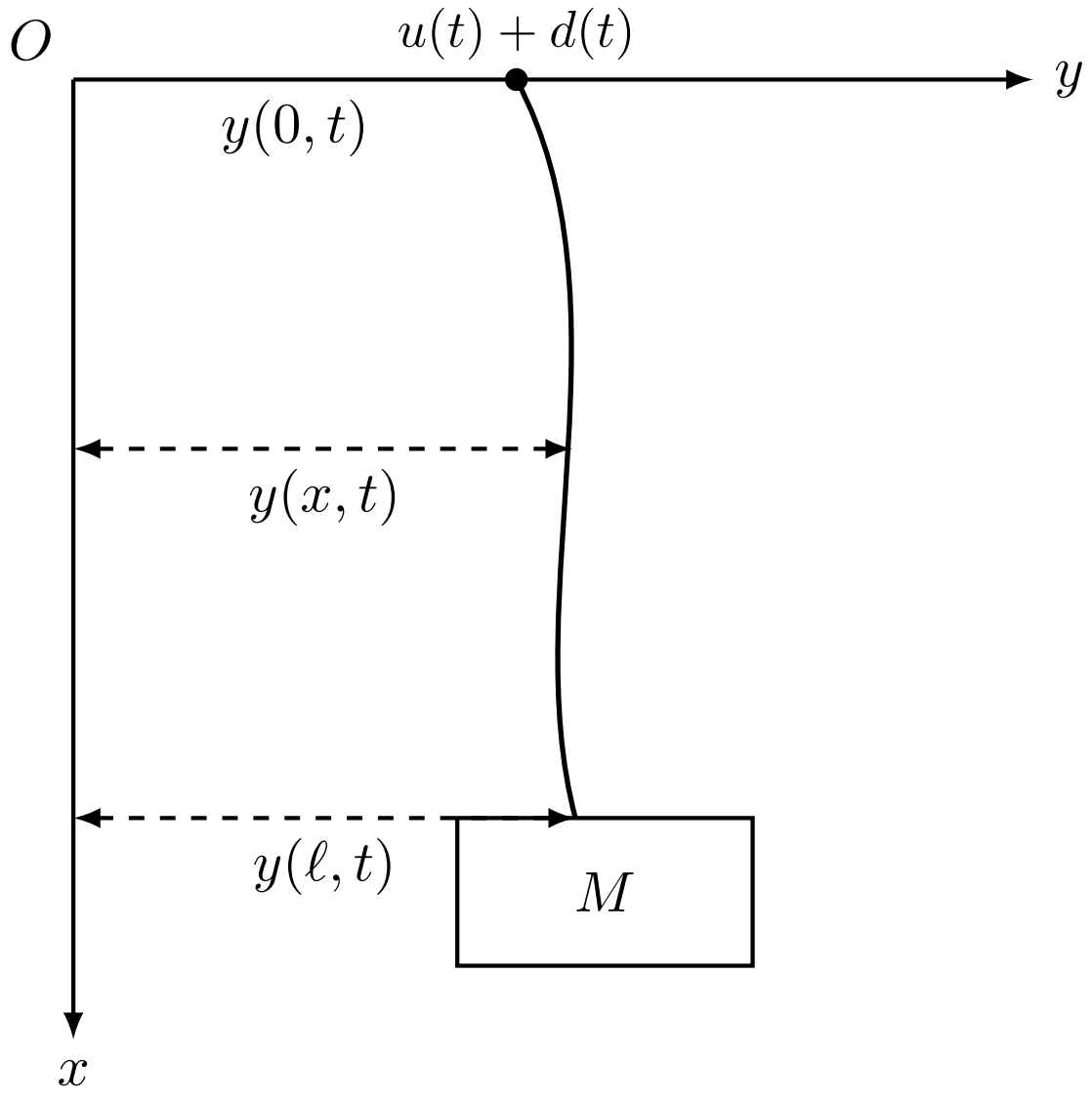

Specifically, the open-loop system is given by
\begin{subequations}\label{eq:openloop}
	\begin{empheq}[left=\empheqlbrace]{alignat=2}
		&y_{tt}-(ay_x)_x=0,
		&&0<x<\ell,\quad t>0,
		\label{eq:pde}\\[0.2em]
		&(ay_x)(0,t)=u(t)+d(t),
		&&t>0,
		\label{eq:control_cond}\\[0.2em]
		&(ay_x)(\ell,t)+My_{tt}(\ell,t)=0,
		&&t>0,
		\label{eq:boundary_dyn}\\[0.2em]
		&y(x,0)=y_0(x),\quad y_t(x,0)=y_1(x),\quad
		&&0<x<\ell.
		\label{eq:initial_cond}
	\end{empheq}
\end{subequations}

Here, $u=u(t)$ is the control input and $d=d(t)$ is an unknown boundary disturbance. The first equation describes the dynamics of the cable. The second equation is the boundary condition at the moving platform, where the control acts and the disturbance enters. The third equation is a dynamic boundary condition associated with the rigid load. The coefficient $a=a(x)$ represents the stiffness of the cable and satisfies
\begin{equation}
	a\in H^1(0,\ell),
	\qquad
	a(x)\geq a_0>0,
	\quad
	\forall\,x\in[0,\ell].
	\label{eq:a_condition}
\end{equation}

Thus, the model couples the distributed dynamics of the cable \eqref{eq:pde} with the dynamics of the load \eqref{eq:boundary_dyn}, making the equations \eqref {eq:openloop} a hybrid system.


For a regular enough solution $y=y(x,t)$ of \eqref{eq:openloop}, we define its energy by
\begin{equation}
	E(t)
	=
	\frac{1}{2}
	\left\{
	\int_0^\ell \left( y_t^2(x,t)+a(x)y_x^2(x,t) \right)dx\,
	+\,\alpha y^2(0,t)\,
	+\,M y_t^2(\ell,t)
	\right\},
	\label{eq:energy}
\end{equation}


where $\alpha>0$ is a constant to be fixed later. The purpose of this paper is to exponentially stabilize the open-loop system \eqref{eq:openloop} by means of a feedback law $u=u(t)$ that suppresses the effects of the unknown perturbation $d=d(t)$. More precisely, given $K>1$, we aim to construct this feedback law such that, for some $\omega>0$ 
\begin{equation}
	E(t)\leq K E(0)e^{-\omega t},
	\qquad t\geq0.
	\label{eq:exp_decay_intro}
\end{equation}


The stabilization problem for the undisturbed system, that is, for $d=0$, was studied by Rao in \cite{rao1993decay}. The system considered there is the same as \eqref{eq:openloop}, with the spatial interval normalized to $(0,1)$. In particular, Rao proposed a feedback law of the form
\begin{equation}
	u_*(t)=\alpha y(0,t)+f(y_t(0,t)),
	\label{eq:rao_feedback}
\end{equation}

where $f\in C(\mathbb{R})$ is a strictly increasing function satisfying $f(0)=0$. When $f$ has linear behaviour, $c_1|s|\leq |f(s)|\leq c_2|s|$ for some $c_1,c_2>0$, \cite{rao1993decay} proves the exponential decay of the corresponding undisturbed system. For the overhead crane model, the asymptotic stabilization of the hybrid PDE--ODE system was proved in \cite{dAndreaNovelBoustanyConradRao1994}, and the strong stability of a model with variable coefficient $a$ and load $M$ was established in \cite{ConradMifdal1998}. Exponential stabilization was obtained in \cite{dAndreaNovelCoron2000} by a backstepping approach. A cable with a tip mass and a control force acting on the mass was considered in \cite{MorgulRaoConrad1994}.

The feedback law \eqref{eq:rao_feedback} is not robust with respect to boundary disturbances. Indeed, consider \eqref{eq:openloop} with \eqref{eq:rao_feedback} and choose 
\begin{equation*}
	d(t)=-\alpha,
	\qquad
	y_0(x)=1,
	\qquad
	y_1(x)=0.
\end{equation*}
Then $y(x,t)\equiv1$ is the unique solution of the resulting closed-loop system. Hence, this solution does not converge to zero as $t\to\infty$.

On the other hand, if the disturbance were known, it could be compensated by taking 
\begin{equation*}
	u(t)=u_*(t)-d(t).
\end{equation*}
However, this is not possible when $d$ is unknown. Thus, the control law must handle the disturbance without using its value.

This requires a new feedback law that preserves the stabilization mechanism while being robust with respect to the unknown disturbance.


The stabilization of PDEs with unknown disturbances, acting in the domain or at the boundary, has been studied for several classes of equations. For the heat equation we can refer to \cite{zgp2025} for distributed disturbances and to \cite{kg2014,lw2015,hcp2020,gh2023,gh2025,zgp2025} for boundary disturbances, see also \cite{zj2017,gp2020,zgp2025} for multidimensional problems. Regarding wave equations, the case of distributed disturbances was considered in \cite{opu2011,fx2015} and the case of boundary disturbances in \cite{gk2012,gj2013,zw2018,mgk2019,ghp2025}. Moving to beam equations, we can mention the work \cite{a2023} for the distributed case and the works \cite{gk2014,jg2015,lx2017} for the boundary case, and for Schr\"odinger equations with boundary disturbances we refer to \cite{gl2014,kg2019}. The closest works to the present one are \cite{mgk2019} and \cite{lx2017}, which consider a wave equation and an Euler--Bernoulli beam with a tip mass subjected to an unknown bounded disturbance acting at the tip mass. In \eqref{eq:openloop}, the disturbance and the control act at the platform $x=0$, while the load at $x=\ell$ is not actuated. The wave equation without load and with a boundary disturbance was considered in \cite{ghp2025}, where the decay rate can be chosen arbitrarily.

In several of these works, the disturbance is assumed to satisfy a known uniform bound and suitable regularity conditions. We adopt the same type of assumptions. First, we assume that there exists a known constant $D>0$ such that
\begin{equation}
	|d(t)|\leq D,
	\qquad
	\forall\,t\geq0.
	\tag{A1}
	\label{eq:d_bound}
\end{equation}

Second, we assume that the disturbance satisfies
\begin{equation}
	d\in W^{2,1}(0,T),
	\qquad \forall T>0.
    \tag{A2}
	\label{eq:d_regularity2}
\end{equation}

The bound in \eqref{eq:d_bound} is used in the construction of the robust feedback. The regularity assumption \eqref{eq:d_regularity2} is used in the well-posedness analysis of the closed-loop system.





A common tool in the stabilization of systems with unknown disturbances is the multivalued sign operator, $\operatorname{sign}: \mathbb{R}\to 2^{\mathbb{R}}$, defined by 
\begin{equation}
	\operatorname{sign}(x)
	=
	\begin{cases}
		\{-1\}, & \text{if }x<0,\\[0.5em]
		[-1,1], & \text{if }x=0,\\[0.5em]
        \{1\}, & \text{if }x>0.
	\end{cases}
	\label{eq:sign_def}
\end{equation}

It satisfies
\begin{equation}
x\delta=|x|,
\qquad
\forall x\in\mathbb{R},\quad
\forall\delta\in\operatorname{sign}(x).
\label{eq:sign_property}
\end{equation}

This property makes the sign operator suitable for handling the effect of an unknown disturbance. We use its multivalued version because it is a maximal monotone operator, which is essential for the well-posedness analysis of the resulting closed-loop system.

To define the feedback law, we introduce an auxiliary function $\phi=\phi(x)$ and a positive scaling parameter $R>0$. The function $\phi$ is defined as the solution of
\begin{equation}
	\left\{
	\begin{aligned}
		&\phi_x(x)
		+
		\phi(x)
		\left|
		\frac{a_x(x)}{a(x)}
		\right|
		=R,
		\qquad x\in(0,\ell),\\[0.2em]
		&\phi(\ell)=-MR.
	\end{aligned}
	\right.
	\label{eq:phisystem}
\end{equation}

Its solution satisfies
\begin{equation}
	\phi(x)<0,
	\qquad
	x\in[0,\ell].
	\label{eq:phi_negative}
\end{equation}

Consequently,
\begin{equation}
	\left\{
	\begin{aligned}
		&\phi_x
		=
		R-\phi\left|\frac{a_x}{a}\right|
		\geq R,\\[0.2em]
		&a\left(\frac{\phi}{a}\right)_x
		=
		\phi_x-\phi\frac{a_x}{a}
		\geq R,\\[0.2em]
		&\phi(0)\leq\phi(\ell)=-MR<0.
	\end{aligned}
	\right.
	\label{eq:phisproperties}
\end{equation}

In particular, $\phi$ is negative and strictly increasing. These properties will be used later to prove the exponential decay of the energy.


We now consider the feedback law:
\begin{equation}
	u(t)
	=
	y_t(0,t)
	+
	\varepsilon R y(0,t)
	+
	D\operatorname{sign}(S(t)),
	\label{eq:feedbacklaw}
\end{equation}

where $\varepsilon>0$ and $R>0$ are suitable constants, and
\begin{equation}
	S(t)
	=
	\left(
	1+\frac{\varepsilon\phi(0)}{a(0)}
	\right)
	\big\{
	y_t(0,t)+\varepsilon R y(0,t)
	\big\}
	+
	\varepsilon\phi(0)y_x(0,t).
	\label{eq:S_sign}
\end{equation}

The first two terms in \eqref{eq:feedbacklaw} provide the stabilizing part of the feedback, while $D\operatorname{sign}(S(t))$ is the robust term used to handle the effect of the unknown disturbance. Note that this term depends on the known bound $D$ and not on the value of $d(t)$.


The main result of this work is the exponential stabilization of the closed-loop system for generalized solutions.

\begin{theorem}[Generalized solution and exponential stabilization]
\label{teo:main_result} Let $K>1$.
There exist positive constants $R$, $\varepsilon$, $\alpha$ and $\omega$ such that the following result holds. Assume that the disturbance satisfies \eqref{eq:d_bound} and \eqref{eq:d_regularity2}. Let $y_0\in H^1(0,\ell)$, $y_1\in L^2(0,\ell)$ and $\eta_0\in \R$. Then, under the feedback law \eqref{eq:feedbacklaw}, the closed-loop system admits a unique generalized solution satisfying
\[ y\in C([0,\infty);H^1(0,\ell)), \qquad
y_t\in C([0,\infty);L^2(0,\ell)), \qquad y(\ell,\cdot)\in C^{1}([0,\infty)),\]
with $\tfrac{d}{dt}y(\ell,t)\Big|_{t=0}=\eta_0$. Moreover, its generalized energy satisfies
\[
E_{\mathrm{gen}}(t)
\leq
K E_{\mathrm{gen}}(0)e^{-\omega t},
\qquad
t\geq0.
\]
\end{theorem}

Here, $\eta_0$ is the initial velocity of the load and $E_{\mathrm{gen}}$ denotes the generalized energy associated with the generalized solution. It is adapted to the lower regularity of these solutions and is defined precisely in \Cref{sec:wellposedness}, see \eqref{eq:generalized_energy}. The precise conditions on the parameters and the complete statement of the result are given in \Cref{thm:expdecaystrong} and \Cref{thm:expdecaygeneralized}.


The proof combines a well-posedness result for strong solutions with an approximation argument that yields the generalized solution. The well-posedness analysis is based on maximal monotone operators and semigroup theory; see \cite{b1973,s1997,b2010,bp1970,cp1972,ds1973,ps2010}. To handle the disturbance in the boundary condition, we introduce a change of variables and formulate the resulting problem as an abstract differential inclusion on a suitable Hilbert space. We then prove the monotonicity and maximality of the associated operator and apply the corresponding evolution result.

The feedback design is based on Lyapunov techniques inspired by Rao \cite{rao1993decay}. In particular, we construct a suitable Lyapunov functional and use \eqref{eq:sign_property} to obtain the exponential decay of the energy.

The paper is organized as follows. In \Cref{sec:wellposedness}, we prove the existence and uniqueness of solutions to the closed-loop system. In \Cref{sec:exponentialdecay}, we design the feedback law and we prove the exponential decay of the energy.


\section{Well-posedness of the closed-loop system}
\label{sec:wellposedness}


In this section we apply semigroup theory to prove the well-posedness of the system \eqref{eq:openloop} with the boundary feedback control given by \eqref{eq:feedbacklaw} and \eqref{eq:S_sign}. Due to the presence of the multivalued sign operator, the closed-loop system becomes a differential inclusion, where this inclusion is located at the boundary condition $x=0$:
\begin{subequations}\label{eq:closedloop}
	\begin{empheq}[left=\empheqlbrace]{alignat=2}
		&y_{tt} - (ay_x)_x = 0, \quad && 0 < x < \ell,\; t > 0, \label{eq:pde_cl} \\[0.2em]
		&(ay_x)(0,t) \in y_t(0,t) + \varepsilon R y(0,t) + d(t) + D \operatorname{sign}(S(t)), \quad && t > 0, \label{eq:control_cond_inclusion} \\[0.2em]
		&(ay_x)(\ell,t) + My_{tt}(\ell,t) = 0, \quad && t > 0, \label{eq:boundary_dyn_cl} \\[0.2em]
		&y(x,0) = y_0(x), \quad y_t(x,0) = y_1(x), \quad && 0 < x < \ell. \label{eq:initial_cond_cl}
	\end{empheq}
\end{subequations}

\medskip
\subsection{Transformation and abstract formulation}
\label{subsec:2.1}

To lift the disturbance from the boundary condition to the PDE, we introduce 
\[
w(x,t)=y(x,t)-\chi(x,t),
\]

where
\[
\chi(x,t)=\varphi^1(x)\psi^1(t)+\varphi^2(x)\psi^2(t).
\]

The functions $\varphi^i$ and $\psi^i$, $i=1,2$, are chosen so that the transformed variable $w$ satisfies the following system:
\begin{subequations}\label{eq:target_w_system}
	\begin{empheq}[left=\empheqlbrace]{alignat=2}
		&w_{tt}-(aw_x)_x=f(x,t),
		&& 0<x<\ell,\; t>0, \\[0.2em]
		&(aw_x)(0,t)\in
		w_t(0,t)+\varepsilon Rw(0,t)
		+D\operatorname{sign}(S_w(t)),\quad
		&& t>0, \\[0.2em]
		&(aw_x)(\ell,t)+Mw_{tt}(\ell,t)=0,
		&& t>0, \\[0.2em]
		&w(x,0)=w_0(x),\quad w_t(x,0)=w_1(x),
		&& 0<x<\ell,
	\end{empheq}
\end{subequations}
where
\begin{equation}
    f(x,t):=-\chi_{tt}(x,t)+(a\chi_x)_x(x,t),
    \label{eq:f_def}
\end{equation}

and
\[
w_0(x)=y_0(x)-\chi(x,0),\qquad w_1(x)=y_1(x)-\chi_t(x,0).
\]

Here, $S_w(t)$ is formulated exactly as $S(t)$ in \eqref{eq:S_sign}, but replacing $y$ with $w$.

To determine the functions defining $\chi$, we impose suitable conditions to cancel the undesired terms arising in the boundary conditions at $x=0$ and $x=\ell$. More precisely, we choose $\varphi^1$ and $\varphi^2$ as polynomials satisfying the interpolation conditions
\[
\begin{aligned}
&\varphi^1(0)=1,\qquad &&\varphi^1_x(0)=0,
&&&\varphi^1(\ell)=0,\qquad &&&&\varphi^1_x(\ell)=0,\\
&\varphi^2(0)=0,\qquad &&\varphi^2_x(0)=1,\
&&&\varphi^2(\ell)=0,\qquad &&&&\varphi^2_x(\ell)=0,
\end{aligned}
\]

and we set
\begin{equation}
\label{eq:psi_def}
    \psi^1(t) = -\frac{\varepsilon\phi(0)}{a(0)+2\varepsilon\phi(0)} 	\int_0^t e^{\varepsilon R(s-t)}d(s)\,ds, \qquad 
    \psi^2(t) = \frac{a(0)+\varepsilon\phi(0)}{a(0)\big(a(0)+2\varepsilon\phi(0)\big)} d(t).
\end{equation}

The functions in \eqref{eq:psi_def} are the solution, with $\psi^1(0)=0$, of
\[\psi^1_t+\varepsilon R\psi^1+d-a(0)\psi^2=0,\qquad\Big(1+\frac{\varepsilon\phi(0)}{a(0)}\Big)\big(\psi^1_t+\varepsilon R\psi^1\big)+\varepsilon\phi(0)\psi^2=0.\]
The first identity cancels the terms outside the multivalued sign operator, and the second one cancels the terms inside its argument, see \Cref{rem:lifting}. Hence, the change of variables preserves the boundary relation at $x=0$ at every time.

We also assume
\begin{equation}
    0<\varepsilon<\varepsilon_1:= -\frac{a(0)}{2\phi(0)},
    \label{eq:epsilon_1}
\end{equation}

so that the denominators in the definitions of $\psi^1$ and $\psi^2$ are well defined.

\begin{remark}
\label{rem:lifting}
Typically, a single pair of separable variables is sufficient to eliminate boundary disturbances. However, in our framework, the boundary condition at $x=0$ generates two simultaneous algebraic constraints: one to cancel the residual terms outside the multivalued sign operator and absorb $d(t)$, and another to eliminate the residual terms inside the argument of the multivalued sign operator. Since a single pair $\varphi(x)\psi(t)$ does not provide enough degrees of freedom to satisfy both constraints at $x=0$ simultaneously, we introduce two pairs of separable variables.
\end{remark}

The change of variables is invertible. Hence, the well-posedness of the transformed system \eqref{eq:target_w_system} implies the well-posedness of the original closed-loop system \eqref{eq:closedloop}.


To study the well-posedness of the transformed system using semigroup theory, we introduce some notation. Let us define the Hilbert space
\begin{equation}
	H := \left\{ (w, z, \xi, \eta) \in H^1(0,\ell) \times L^2(0,\ell) \times \R \times \R : w(\ell) = \xi \right\},
\end{equation}

equipped with the inner product
\begin{equation}
	\left\langle (w,z,\xi,\eta), (\widetilde{w},\widetilde{z},\widetilde{\xi},\widetilde{\eta}) \right\rangle_{E} := \int_0^{\ell} \big( aw_x \widetilde{w}_x + z\widetilde{z} \big) dx + \alpha w(0)\widetilde{w}(0) + M\eta\widetilde{\eta}. \label{eq:inner_product}
\end{equation}

The induced norm is equivalent to the standard norm of $H^1(0,\ell)\times L^2(0,\ell)\times\R^2$, and therefore $(H,\langle\cdot,\cdot\rangle_E)$ is a Hilbert space.

	For a state vector $X(t) = (w, w_t, w(\ell), w_t(\ell))$, we have $\|X(t)\|_E^2 = 2E(t)$, where $E(t)$ denotes the energy of the system, given by \eqref{eq:energy}.


We now define the operator $\A : D(\A) \subset H \to H$ as
\begin{equation}
	\A(w,z,\xi,\eta) := \left( -z, \; -(aw_x)_x, \; -\eta, \; \frac{1}{M}(aw_x)(\ell) \right), \label{eq:operator_A_def}
\end{equation}
with domain 
\begin{equation}
	D(\A) := \left\{ (w,z,\xi,\eta) \in  H^2(0,\ell) \times H^1(0,\ell) \times \R^2  : \;
	\begin{aligned}
		& w(\ell) = \xi, \quad z(\ell) = \eta, \\[0.2em]
		&(aw_x)(0) \in z(0) + \varepsilon R w(0) + D \operatorname{sign}(S)
	\end{aligned}
	\right\}, \label{eq:domain_A}
\end{equation}

where the argument $S$ inside the multivalued sign operator is defined as
\begin{equation}
	S := \left(1 + \frac{\varepsilon \phi(0)}{a(0)}\right) \big\{ z(0) + \varepsilon R w(0) \big\} + \varepsilon \phi(0) w_x(0).
	\label{eq:S_operator_def}
\end{equation}

Although the expression defining $\A$ is linear in its components, its domain is not a linear subspace of $H$ due to the boundary inclusion involving the multivalued sign operator. Therefore, $\A$ is a nonlinear operator.


Using this framework, the transformed system \eqref{eq:target_w_system} is equivalent to
\begin{equation}
	\left\{
	\begin{aligned}
		&\frac{d}{dt} X(t) + \A X(t) \;=\; F(t), \quad t > 0, \\[0.2em]
		&X(0) = X_0,
	\end{aligned}
	\right. \label{eq:abstract_cauchy_problem}
\end{equation}

where $X_0 = (w_0, z_0, \xi_0, \eta_0)$ is the initial state and $F(t) = \big( 0, \, f(\cdot,t), \, 0, \, 0 \big)$.


Without the change of variables, the disturbance would appear in the boundary condition contained in $D(\A)$, resulting in a time-dependent domain, which would prevent us from using the standard theory of semigroups. 

\medskip
\subsection{Maximal monotonicity of the operator}
\label{subsec:2.2}

We now prove the well-posedness of \eqref{eq:abstract_cauchy_problem} using the theory of maximal monotone operators. The main properties needed below are the monotonicity and maximality of $\A$.


The inner product $\langle\cdot,\cdot\rangle_E$ is not suitable for proving the monotonicity of $\A$. We therefore introduce an equivalent inner product adapted to the Lyapunov functional used in the stabilization analysis
\begin{align}
	\langle X,\widetilde X\rangle_V
	={}&
	\int_0^\ell
	(a-2\varepsilon)w_x\widetilde w_x\,dx
	+
	\int_0^\ell
	(1-2\varepsilon\phi^2-\varepsilon)
	z\widetilde z\,dx
	+
	(\alpha-\varepsilon\ell R^2-\varepsilon M R^2)
	w(0)\widetilde w(0)
    \nonumber\\[0.1em]
	&+
	M(1-\varepsilon)\eta\widetilde\eta
	+
	2\varepsilon
	\int_0^\ell
	(\phi z+w_x)
	(\phi\widetilde z+\widetilde w_x)\,dx
	+
	\varepsilon
	\int_0^\ell
	(Rw(0)+z)
	(R\widetilde w(0)+\widetilde z)\,dx
	\nonumber\\[0.3em]
	&+
	\varepsilon M
	(Rw(0)+\eta)
	(R\widetilde w(0)+\widetilde\eta).
\label{eq:inner_product_V_full}
\end{align}

\begin{remark}
    For a state $ X(t)=\big(w,w_t,w(\ell),w_t(\ell)\big)$, the induced norm satisfies $ \|X(t)\|_V^2=2V(t)$, where $V$ is the Lyapunov functional introduced in \Cref{sec:exponentialdecay}.
\end{remark}




\begin{lemma}[Equivalent inner product]
\label{lema:equiv_norms}
Assume that
\[
0<R<\frac{1}{\ell+M},
\qquad
0<\varepsilon<\min\{\varepsilon_1,\varepsilon_2,\varepsilon_3,\varepsilon_4\}
\qquad \text{and}\qquad 
\alpha=2\varepsilon R\left(1+\frac{\varepsilon\phi(0)}{a(0)}\right),
\]

where $\varepsilon_1$ is given by \eqref{eq:epsilon_1}, and
\[
\varepsilon_2:=\frac{a_0}{2},
\qquad
\varepsilon_3:=\frac{1}{1+2\phi(0)^2},
\qquad
\varepsilon_4:=1.
\]

Then $\langle\cdot,\cdot\rangle_V$ is an inner product on $H$.
Moreover, there exist constants $c,C>0$ such that

\begin{equation}
	c\|X\|_E^2
	\leq
	\|X\|_V^2
	\leq
	C\|X\|_E^2,
	\qquad
	\forall X\in H.
\label{eq:norm_equivalence}
\end{equation}
\end{lemma}

\begin{proof}
We prove the lemma in two steps. First, we show that $\langle\cdot,\cdot\rangle_V$ is bilinear, symmetric and positive definite. Second, we establish the equivalence of the induced norms in \eqref{eq:norm_equivalence}. Together, these properties ensure that $\langle\cdot,\cdot\rangle_V$ is indeed an inner product on $H$ and that $(H,\langle\cdot,\cdot\rangle_V)$ is a Hilbert space whose induced norm is equivalent to $\|\cdot\|_E$.

The bilinearity and symmetry of $\langle\cdot,\cdot\rangle_V$ follow directly from its definition \eqref{eq:inner_product_V_full}. We now prove that it is positive definite.

Since $\phi$ is negative and increasing, we have $|\phi(x)|\leq|\phi(0)|$ for all $x\in[0,\ell]$. Moreover, the assumptions on $\varepsilon$ give
\[
a(x)-2\varepsilon>0,
\qquad
1-2\varepsilon\phi(x)^2-\varepsilon>0,
\qquad
M(1-\varepsilon)>0.
\]

Also, $\varepsilon<\varepsilon_1$ implies
\[
1+\frac{\varepsilon\phi(0)}{a(0)}>0,
\]

and hence $\alpha>0$. Using the definition of $\alpha$, we obtain 
\[
\alpha-\varepsilon R^2(\ell+M)
=
\varepsilon R
\left\{
2-R(\ell+M)
+2\frac{\varepsilon\phi(0)}{a(0)}
\right\}>0.
\]

Indeed, $0<R<(\ell+M)^{-1}$ and $\varepsilon<\varepsilon_1$ ensure that the expression in braces is positive. Therefore, $\langle\cdot,\cdot\rangle_V$ is positive definite and hence an inner product on $H$.

It remains to prove the equivalence of the induced norms. We first prove the lower bound. By dropping the non-negative completed square terms in \eqref{eq:inner_product_V_full} and using the strict positivity of the remaining coefficients, we obtain
\[
\|X\|_V^2
\geq
c\left(
\int_0^\ell a|w_x|^2\,dx
+\int_0^\ell |z|^2\,dx
+\alpha|w(0)|^2
+M|\eta|^2
\right)
=c\|X\|_E^2,
\]

for some constant $c>0$.

Finally, by expanding the products in \eqref{eq:inner_product_V_full} and simplifying, we obtain
\[
\|X\|_V^2=\|X\|_E^2+2\varepsilon\rho(X),
\]
where 
\[
	\rho(X) = 2\int_0^\ell \phi z w_x\,dx + Rw(0)\int_0^\ell z\,dx + RMw(0)\eta.
\]

The upper bound follows by applying Young's inequality to the terms in $\rho(X)$. Therefore,
\[
\|X\|_V^2
\leq
C\|X\|_E^2,
\]
for some $C>0$ and this completes the proof.
\end{proof}

We now prove that the operator $\A$ defined in \eqref{eq:operator_A_def} and \eqref{eq:domain_A} is monotone. For this purpose, we use the modified inner product introduced in \eqref{eq:inner_product_V_full}.

\medskip
\begin{proposition}[Monotonicity of $\mathcal{A}$] \label{pro:monotonicity_A}
Assume that
\[
0<R<\frac{1}{\ell+M},
\qquad
0<\varepsilon<\min\{\varepsilon_1,\varepsilon_2,\varepsilon_3,\varepsilon_4, \varepsilon_5\}
\qquad \text{and}\qquad 
\alpha=2\varepsilon R\left(1+\frac{\varepsilon\phi(0)}{a(0)}\right),
\]

where $\varepsilon_1$ is given by \eqref{eq:epsilon_1}, and
\[
\varepsilon_2:=\frac{a_0}{2},
\qquad
\varepsilon_3:=\frac{1}{1+2\phi(0)^2},
\qquad
\varepsilon_4:=1,
\qquad
\varepsilon_5 := \left( -\phi(0) + \frac{R(\ell+M)}{4} - \frac{\phi(0)}{a(0)} \right)^{-1}.
\]

Then, the operator $\A$ is monotone in $H$, that is,
\begin{equation}
	\langle \mathcal{A}X - \mathcal{A}\widetilde{X}, X - \widetilde{X} \rangle_V \ge 0, \quad \forall\, X, \widetilde{X} \in D(\mathcal{A}), 
	\label{eq:monotonicity}
\end{equation}
    
\end{proposition}

\begin{proof}
Since the operator $\mathcal A$ is nonlinear only at the boundary condition $x=0$ of its domain, we first compute $\langle \mathcal AX,X\rangle_V$ for a single state $X=(w,z,w(\ell),z(\ell))\in D(\mathcal A)$, before evaluating the multivalued boundary condition at $x=0$.
	
Recalling that
\[
\A X= \left( -z,-(aw_x)_x,-z(\ell),\frac{1}{M}(aw_x)(\ell) \right),
\]

and using the definition of the modified inner product, we write
\[
\langle\A X,X\rangle_V =I_1+I_2+I_3+I_4+I_5+I_6+I_7,
\]

where \(I_1,\ldots,I_7\) denote the terms arising from the definition of the inner product \(\langle\cdot,\cdot\rangle_V\) in \eqref{eq:inner_product_V_full}.

\textit{Step 1: Computation of the terms $I_1,\ldots,I_7$.}

For $I_1$, integration by parts gives
\begin{align*}
	I_1
	&=\int_0^\ell (a-2\varepsilon)(-z_x)w_x\,dx\\
	&=\int_0^\ell z(aw_x)_x\,dx
	-z(\ell)(aw_x)(\ell)+z(0)(aw_x)(0)
	+2\varepsilon\int_0^\ell z_xw_x\,dx.
\end{align*}

The terms $I_2$, $I_3$, and $I_4$ are given by
\begin{align*}
	I_2 &=-(1-\varepsilon)\int_0^\ell (aw_x)_xz\,dx
	+2\varepsilon\int_0^\ell \phi^2(aw_x)_xz\,dx,
	\\[1ex]
	I_3 &=-(\alpha-\varepsilon\ell R^2-\varepsilon MR^2)
	z(0)w(0),
	\\[1ex]
	I_4 &=(1-\varepsilon)(aw_x)(\ell)z(\ell).
\end{align*}

For $I_5$, expanding the product gives
\begin{align*}
	I_5
	&=2\varepsilon\int_0^\ell
	\bigl(\phi(-(aw_x)_x)-z_x\bigr)
	(\phi z+w_x)\,dx\\
	&=-2\varepsilon\int_0^\ell \phi^2(aw_x)_xz\,dx
	-2\varepsilon\int_0^\ell \phi(aw_x)_xw_x\,dx
	-2\varepsilon\int_0^\ell \phi zz_x\,dx
	-2\varepsilon\int_0^\ell z_xw_x\,dx.
\end{align*}

Rewriting the integrands as exact derivatives, we obtain
\begin{align*}
	I_5
	&=-2\varepsilon\int_0^\ell \phi^2(aw_x)_xz\,dx
	-2\varepsilon\int_0^\ell
	\left(\frac{\phi}{a}\right)
	\frac{1}{2}\frac{d}{dx}(aw_x)^2\,dx
	-2\varepsilon\int_0^\ell
	\phi\frac{1}{2}\frac{d}{dx}(z^2)\,dx
	-2\varepsilon\int_0^\ell z_xw_x\,dx.
\end{align*}

Integrating by parts yields
\begin{align*}
	I_5
	&=-2\varepsilon\int_0^\ell \phi^2(aw_x)_xz\,dx\\
	&\quad
	+\varepsilon\int_0^\ell
	\left(\frac{\phi}{a}\right)_x(aw_x)^2\,dx
	-\varepsilon\frac{\phi(\ell)}{a(\ell)}(aw_x)^2(\ell)
	+\varepsilon\frac{\phi(0)}{a(0)}(aw_x)^2(0)\\
	&\quad
	+\varepsilon\int_0^\ell \phi_xz^2\,dx
	-\varepsilon\phi(\ell)z^2(\ell)
	+\varepsilon\phi(0)z^2(0)\\
	&\quad
	-2\varepsilon\int_0^\ell z_xw_x\,dx.
\end{align*}

For $I_6$, expanding the product and applying the fundamental theorem of calculus, we obtain
\begin{align*}
	I_6
	&=\varepsilon\int_0^\ell
	\bigl(-Rz(0)-(aw_x)_x\bigr)(Rw(0)+z)\,dx\\
	&=-\varepsilon\ell R^2z(0)w(0)
	-\varepsilon Rz(0)\int_0^\ell z\,dx
	-\varepsilon Rw(0)(aw_x)(\ell)
	+\varepsilon Rw(0)(aw_x)(0)
	-\varepsilon\int_0^\ell (aw_x)_xz\,dx.
\end{align*}

Finally, $I_7$ is given by
\begin{align*}
	I_7
	&=\varepsilon M
	\left(-Rz(0)+\frac{1}{M}(aw_x)(\ell)\right)
	(Rw(0)+z(\ell))\\
	&=-\varepsilon MR^2z(0)w(0)
	-\varepsilon MRz(0)z(\ell)
	+\varepsilon Rw(0)(aw_x)(\ell)
	+\varepsilon(aw_x)(\ell)z(\ell).
\end{align*}

\textit{Step 2: Combination, factorization and bounding.}

Adding $I_1+\cdots+I_7$, several terms cancel. Factoring $(aw_x)(0)$ from the remaining boundary terms, we obtain
\begin{align}
	\begin{aligned}
		\langle \mathcal AX,X\rangle_V
		=&-\alpha z(0)w(0)
		-\varepsilon\phi(\ell)z^2(\ell)
		+\varepsilon\phi(0)z^2(0)\\[1ex]
		&+(aw_x)(0)
		\big\{z(0)+\varepsilon Rw(0)
		+\varepsilon\phi(0)w_x(0)\big\}\\
		&+\varepsilon\int_0^\ell
		\left(\frac{\phi}{a}\right)_x(aw_x)^2\,dx
		-\varepsilon\frac{\phi(\ell)}{a(\ell)}(aw_x)^2(\ell)\\
		&+\varepsilon\int_0^\ell\phi_xz^2\,dx
		-\varepsilon Rz(0)\int_0^\ell z\,dx
		-\varepsilon MRz(0)z(\ell).
        \label{eq:monotonicity1}
	\end{aligned}
\end{align}

Using the properties of $\phi$ given in \eqref{eq:phisproperties}, we obtain lower bounds for the terms in the third line of \eqref{eq:monotonicity1}. Next, we apply Young's inequality $uv\leq \frac{1}{2\delta}u^2+\frac{\delta}{2}v^2$ to the two terms in the fourth line, with $\delta=2$. Moreover, substituting $$\alpha=2\varepsilon R \left(1+\frac{\varepsilon\phi(0)}{a(0)}\right),$$ we obtain
\begin{align*}
	\langle \mathcal AX,X\rangle_V
	\geq{}&
	-2\varepsilon R
	\left(1+\frac{\varepsilon\phi(0)}{a(0)}\right)
	z(0)w(0)
	+\left(\varepsilon\phi(0)
	-\frac{\varepsilon R(\ell+M)}{4}\right)z^2(0)\\
	&+(aw_x)(0)
	\big\{z(0)+\varepsilon Rw(0)
	+\varepsilon\phi(0)w_x(0)\big\}\\
	&+\varepsilon R\int_0^\ell aw_x^2\,dx
	+\varepsilon MR(aw_x^2)(\ell).
\end{align*}

Since $\varepsilon$, $M$, $R$, and $a(\ell)$ are strictly positive, we may discard the last two nonnegative terms. Thus,
\begin{align}
	\begin{aligned}
		\langle \mathcal AX,X\rangle_V
		\geq &
		-2\varepsilon R
		\left(1+\frac{\varepsilon\phi(0)}{a(0)}\right)
		z(0)w(0)
		+\left(\varepsilon\phi(0)
		-\frac{\varepsilon R(\ell+M)}{4}\right)z^2(0)\\[1ex]
		&+(aw_x)(0)
		\big\{z(0)+\varepsilon Rw(0)
		+\varepsilon\phi(0)w_x(0)\big\}.
	\end{aligned}
	\label{eq:monotonicity2}
\end{align}

\textit{Step 3: Extension to differences of states and the multivalued boundary condition.}

We now consider two states and analyse the monotonicity expression $\langle \A X-\A \widetilde X, X-\widetilde X\rangle_V$.

From the nonlinear boundary condition in $D(\mathcal A)$, we have
\begin{equation}
	\begin{aligned}
		a(0)(w-\widetilde w)_x(0)
		\in{}&(z-\widetilde z)(0)
		+\varepsilon R(w-\widetilde w)(0)
		+D\operatorname{sign}(S)
		-D\operatorname{sign}(\widetilde S),
	\end{aligned}
    \label{eq:inclusion_domain_A}
\end{equation}

where $S$ and $\widetilde S$ are given by \eqref{eq:S_operator_def} for $X$ and $\widetilde X$, respectively. 

Substituting the inclusion \eqref{eq:inclusion_domain_A} into the factored boundary term of \eqref{eq:monotonicity2} gives
\begin{align*}
	&a(0)(w-\widetilde w)_x(0)
	\Bigl\{(z-\widetilde z)(0)
	+\varepsilon R(w-\widetilde w)(0)
	+\varepsilon\phi(0)(w-\widetilde w)_x(0)\Bigr\}\\
	=\;&\Bigl\{(z-\widetilde z)(0)
	+\varepsilon R(w-\widetilde w)(0)\Bigr\}^2\\
	&+\frac{\varepsilon\phi(0)}{a(0)}
	a(0)(w-\widetilde w)_x(0)
	\Bigl\{(z-\widetilde z)(0)
	+\varepsilon R(w-\widetilde w)(0)\Bigr\}\\
	&+D\bigl(\operatorname{sign}(S)
	-\operatorname{sign}(\widetilde S)\bigr)
	\Bigl\{(z-\widetilde z)(0)
	+\varepsilon R(w-\widetilde w)(0)
	+\varepsilon\phi(0)(w-\widetilde w)_x(0)\Bigr\}.
\end{align*}

Re-substituting \eqref{eq:inclusion_domain_A} into the second term, we obtain
\begin{align*}
	&a(0)(w-\widetilde w)_x(0)
	\Bigl\{(z-\widetilde z)(0)
	+\varepsilon R(w-\widetilde w)(0)
	+\varepsilon\phi(0)(w-\widetilde w)_x(0)\Bigr\}\\[1ex]
	=\;&\left(1+\frac{\varepsilon\phi(0)}{a(0)}\right)
	\Bigl\{(z-\widetilde z)(0)
	+\varepsilon R(w-\widetilde w)(0)\Bigr\}^2
    +D\bigl(\operatorname{sign}(S)
	-\operatorname{sign}(\widetilde S)\bigr)(S-\widetilde S).
\end{align*}

Since the multivalued sign operator $\operatorname{sign}(\cdot)$ is monotone, we have
\[
D\bigl(\operatorname{sign}(S) -\operatorname{sign}(\widetilde S)\bigr)(S-\widetilde S)\geq 0.
\]

Substituting this estimate back into \eqref{eq:monotonicity2} and expanding the algebraic product, we obtain
\begin{align*}
	\langle \mathcal AX-\mathcal A\widetilde X,
	X-\widetilde X\rangle_V
	\geq{}&
	(\varepsilon R)^2
	\left(1+\frac{\varepsilon\phi(0)}{a(0)}\right)
	(w-\widetilde w)^2(0)\\
	&+\left\{
	1+\varepsilon\left(
	\phi(0)-\frac{R(\ell+M)}{4}
	+\frac{\phi(0)}{a(0)}
	\right)\right\}
	(z-\widetilde z)^2(0).
\end{align*}

Since $0<\varepsilon<\varepsilon_5$, we have \eqref{eq:monotonicity}, and this completes the proof of the proposition.
\end{proof}


\begin{proposition}[Maximality of $\mathcal{A}$]
\label{pro:maximality_A}
Under the assumptions of \Cref{pro:monotonicity_A}, the operator $\A$ satisfies the range condition $\mc R(I+\A)=H$. 
\end{proposition}

\begin{proof}
Let $Y=(f_1,f_2,\mu_1,\mu_2)\in H$. We prove that there exists $X=(w,z,\xi,\eta)\in D(\mathcal A)$ such that
\[
(I+\mathcal A)X=Y.
\]
This is equivalent to solving
\begin{subequations}\label{eq:max_resolvent_eq}
	\begin{empheq}[left=\empheqlbrace]{alignat=2}
		&w-z=f_1, \label{eq:max_resolvent_eq.a}\\
		&z-(aw_x)_x=f_2, \label{eq:max_resolvent_eq.b}\\
		&\xi-\eta=\mu_1, \label{eq:max_resolvent_eq.c}\\
		&\eta+\frac{1}{M}(aw_x)(\ell)=\mu_2, \label{eq:max_resolvent_eq.d}
	\end{empheq}
\end{subequations}
with
\begin{subequations}\label{eq:max_X_in_domain}
	\begin{empheq}[left=\empheqlbrace]{alignat=2}
		&(w,z,\xi,\eta)\in
		H^2(0,\ell)\times H^1(0,\ell)\times\mathbb R\times\mathbb R,
		\label{eq:max_X_in_domain.a}\\
		&w(\ell)=\xi, \label{eq:max_X_in_domain.b}\\
		&z(\ell)=\eta, \label{eq:max_X_in_domain.c}\\
		&(aw_x)(0)-z(0)-\varepsilon Rw(0)
		\in D\operatorname{sign}(S).
		\label{eq:max_X_in_domain.d}
	\end{empheq}
\end{subequations}

Eliminating $z$, $\xi$, and $\eta$ from \eqref{eq:max_resolvent_eq} and \eqref{eq:max_X_in_domain},
we reduce the problem to finding $w\in H^2(0,\ell)$ satisfying
\begin{subequations}\label{eq:max_system}
	\begin{empheq}[left=\empheqlbrace]{alignat=2}
		&w-(aw_x)_x=g, \label{eq:max_system.a}\\
		&(aw_x)(\ell)+Mw(\ell)=m, \label{eq:max_system.b}\\
		&(aw_x)(0)-A_1w(0)+f_1(0)
		\in D\operatorname{sign}(\widetilde S),
		\label{eq:max_system.c}
	\end{empheq}
\end{subequations}
where
\[
g=f_2+f_1\in L^2(0,\ell),\qquad
m=M(\mu_1+\mu_2),
\]
and
\[
A_1=1+\varepsilon R,\qquad
A_2=1+\frac{\varepsilon\phi(0)}{a(0)},\qquad
A_3=\varepsilon\phi(0),
\]
with
\begin{equation}
	\widetilde S
	=A_2\bigl(A_1w(0)-f_1(0)\bigr)+A_3w_x(0).
	\label{eq:max_S_tilde}
\end{equation}

To handle the multivalued boundary condition, we introduce an auxiliary problem by replacing $D\operatorname{sign}(\widetilde S)$ with $Db$, where $b\in[-1,1]$. Thus, we consider
\begin{subequations}\label{eq:max_auxsystem}
	\begin{empheq}[left=\empheqlbrace]{alignat=2}
		&w-(aw_x)_x=g, \label{eq:max_auxsystem.a}\\
		&(aw_x)(\ell)+Mw(\ell)=m, \label{eq:max_auxsystem.b}\\
		&(aw_x)(0)-A_1w(0)=Db-f_1(0).
		\label{eq:max_auxsystem.c}
	\end{empheq}
\end{subequations}

For each $b\in[-1,1]$, we first prove that \eqref{eq:max_auxsystem} admits a unique solution $w_b\in H^2(0,\ell)$. Its weak formulation is
\begin{equation}
	\mathfrak a(w,h)=\mathfrak L(h),
	\qquad \forall h\in H^1(0,\ell),
	\label{eq:max.lm}
\end{equation}
where
\begin{align*}
	\mathfrak a(w,h)
	&=\int_0^\ell wh\,dx
	+\int_0^\ell aw_xh_x\,dx
	+Mw(\ell)h(\ell)+A_1w(0)h(0),\\[1ex]
	\mathfrak L(h)
	&=\int_0^\ell gh\,dx
	+mh(\ell)+(f_1(0)-Db)h(0).
\end{align*}

Since $a(x)\geq a_0>0$, $M>0$, and $A_1>0$, the bilinear form $\mathfrak a(\cdot,\cdot)$ is continuous and coercive on $H^1(0,\ell)$. Moreover, since $g\in L^2(0,\ell)$, the linear functional $\mathfrak L(\cdot)$ is continuous on $H^1(0,\ell)$. Hence, by the Lax--Milgram theorem \cite[Corollary 5.8]{bre2010}, there exists a unique weak solution $w_b\in H^1(0,\ell)$ of \eqref{eq:max.lm}.

In addition, \eqref{eq:max.lm} implies, in the distributional sense, that
\begin{equation}
	-(a{w_b}_x)_x=g-w_b\in L^2(0,\ell).
	\label{eq:max.regularity}
\end{equation}

Consequently, $a{w_b}_x\in H^1(0,\ell)$. Since $a\in H^1(0,\ell)$ and $a(x)\geq a_0>0$, we also have $a^{-1}\in H^1(0,\ell)$. Using the fact that $H^1(0,\ell)$ is an algebra, it follows that
\[
{w_b}_x=a^{-1}(a{w_b}_x)\in H^1(0,\ell),
\]

and therefore $w_b\in H^2(0,\ell)$.

It remains to verify the boundary conditions in \eqref{eq:max_auxsystem}. Since $w_b\in H^2(0,\ell)$, integration by parts in \eqref{eq:max.lm} is justified. Using \eqref{eq:max.regularity}, we obtain
\begin{align*}
	\bigl\{(a{w_b}_x)(0)-A_1w_b(0)-Db+f_1(0)\bigr\}h(0)&\\
	\quad+
	\bigl\{-(a{w_b}_x)(\ell)-Mw_b(\ell)+m\bigr\}h(\ell)&\;=0,
	\qquad \forall h\in H^1(0,\ell).
\end{align*}

Since the traces $h(0)$ and $h(\ell)$ can be prescribed independently, both coefficients must vanish. Thus, $w_b$ satisfies the boundary conditions in \eqref{eq:max_auxsystem}, and is its unique solution.

Since the auxiliary problem \eqref{eq:max_auxsystem} is linear in $g$, $m$, $f_1(0)$, and $b$, its solution depends affinely on $b$. Hence, we can write
\begin{equation*}
	w_b=\bar w+b\widetilde w,
	\label{eq:max.wb_decomposition}
\end{equation*}

where $\bar w$ and $\widetilde w$ are the unique solutions of the following problems:
\begin{subequations}\label{eq:system_wbar}
	\begin{empheq}[left=\empheqlbrace]{alignat=2}
		&\bar w-(a\bar w_x)_x=g,\nonumber\\
		&(a\bar w_x)(\ell)+M\bar w(\ell)=m,\nonumber\\
		&(a\bar w_x)(0)-A_1\bar w(0)=-f_1(0),\nonumber
	\end{empheq}
\end{subequations}
and
\begin{subequations}\label{eq:system_wstar}
	\begin{empheq}[left=\empheqlbrace]{alignat=2}
		&\widetilde w-(a\widetilde w_x)_x=0,\nonumber\\
		&(a\widetilde w_x)(\ell)+M\widetilde w(\ell)=0,\nonumber\\
		&(a\widetilde w_x)(0)-A_1\widetilde w(0)=D.\nonumber
	\end{empheq}
\end{subequations}

We now use this representation to choose $b\in[-1,1]$ so that the original multivalued boundary condition is satisfied. Substituting $w_b=\bar w+b\widetilde w$ into \eqref{eq:max_S_tilde}, we obtain
\[
	\widetilde S(b)
	=\big\{A_2\bigl(A_1\bar w(0)-f_1(0)\bigr)
	+A_3\bar w_x(0)\big\}
	+\big\{A_2A_1\widetilde w(0)
	+A_3\widetilde w_x(0)\big\}b
    =B_1+B_2b,
\]

where $B_1,B_2\in\mathbb R$ are independent of $b$. In particular, $\widetilde S(b)$ is continuous on $[-1,1]$. It therefore suffices to find $b^*\in[-1,1]$ such that
\[
b^*\in\operatorname{sign}(\widetilde S(b^*)).
\]

We distinguish three cases:
\begin{itemize}
	\item If $\widetilde S(1)\geq0$, we choose $b^*=1$. Then $1\in\operatorname{sign}(\widetilde S(1))$.
	
	\item If $\widetilde S(-1)\leq0$, we choose $b^*=-1$. Then $-1\in\operatorname{sign}(\widetilde S(-1))$.
	
	\item Otherwise, $\widetilde S(1)<0$ and $\widetilde S(-1)>0$. By the intermediate value theorem,
	there exists $b^*\in(-1,1)$ such that $\widetilde S(b^*)=0$. Since $\operatorname{sign}(0)=[-1,1]$, we also have $b^*\in\operatorname{sign}(\widetilde S(b^*))$.
\end{itemize}

In all cases, the corresponding solution $w_{b^*}$ satisfies \eqref{eq:max_system}. This proves the range condition and completes the proof.

\end{proof}

In view of \Cref{pro:monotonicity_A}, \Cref{pro:maximality_A} and \cite[Proposition 2.2]{b1973} we conclude that the operator $\A$, defined by \eqref{eq:operator_A_def} and \eqref{eq:domain_A}, is maximal monotone.

We next prove that the domain of $\A$ is dense in $H$. This property will be used to establish the existence of generalized solutions.

\begin{proposition}[Density of the domain]
\label{pro:density_domain}
Under the assumptions of \Cref{pro:monotonicity_A}, the domain $D(\A)$ is dense in $H$.
\end{proposition}

\begin{proof}
To prove that $D(\A)$ is dense in $H$, we introduce the set
\begin{equation*}
	D_0 :=
	\left\{
	(w,z,\xi,\eta)\in
	C^\infty([0,\ell])\times C^\infty([0,\ell])\times\mathbb{R}^2:\;\;
	\begin{aligned}
		&w(\ell)=\xi,\quad z(\ell)=\eta,\\
		&w_x(0)=0,\quad z(0)+\varepsilon Rw(0)=0\;
	\end{aligned}
	\right\}.
\end{equation*}

By construction, $D_0\subset D(\A)$. Indeed, the boundary conditions at $x=0$ imply that $S=0$ and
\[
(aw_x)(0)-z(0)-\varepsilon Rw(0)
=0\in D\operatorname{sign}(0).
\]

Moreover, $D_0$ is dense in $H$, since smooth functions can approximate the first two components in $H^1(0,\ell)$ and $L^2(0,\ell)$, respectively, while satisfying the endpoint conditions through suitable smooth corrections. Therefore, $D(\A)$ is dense in $H$.
\end{proof}

\subsection{Existence and uniqueness of solutions}

We have proved that $\A$ is maximal monotone and that its domain is dense in $H$. We now use these properties to establish the existence and uniqueness of solutions to the Cauchy problem \eqref{eq:abstract_cauchy_problem}.

We first consider strong solutions, which require additional regularity of the disturbance.

\begin{theorem}[Strong solution]
\label{thm:strong_solution}
Assume the hypotheses of \Cref{pro:monotonicity_A}. Moreover, assume that the disturbance satisfies \eqref{eq:d_bound} and the following additional regularity condition
\begin{equation}
d\in W^{3,1}(0,T),
\qquad \forall T>0.
\tag{A2*}
\label{eq:d_regularity1}
\end{equation}
Let $y_0\in H^2(0,\ell)$ and $y_1\in H^1(0,\ell)$ satisfy
\[(ay_{0,x})(0)\in y_1(0)+\varepsilon Ry_0(0)+d(0)+D\operatorname{sign}(S(0)),\]
where $S(0)$ is given by \eqref{eq:S_sign} with $y(\cdot,0)=y_0$ and $y_t(\cdot,0)=y_1$. Then, there exists a unique strong solution $y=y(x,t)$ of the closed-loop system \eqref{eq:closedloop}. Moreover,
\[
y\in W^{1,1}
(0,T;H^1(0,\ell)),
\qquad
y_t\in W^{1,1}
(0,T;L^2(0,\ell)), \qquad \forall T>0,
\]
and
\[
y(\cdot,t)\in H^2(0,\ell),
\qquad
y_t(\cdot,t)\in H^1(0,\ell),
\qquad
\text{for every }t\geq 0.
\]
\end{theorem}

\begin{proof}
Fix $T>0$. Let $X_0:=\big(y_0-\chi(\cdot,0),y_1-\chi_t(\cdot,0),y_0(\ell),y_1(\ell)\big)$. Since $\chi(\ell,t)=\chi_t(\ell,t)=0$ and the identities defining $\psi^1$ and $\psi^2$ hold at $t=0$, the compatibility condition in the statement is equivalent to $X_0\in D(\A)$. By the regularity of the disturbance, $d\in W^{3,1}(0,T)$, the temporal functions defining
$\chi(x,t)$ have sufficient regularity to ensure that 
\[
f=-\chi_{tt}+(a\chi_x)_x
\in W^{1,1}(0,T;L^2(0,\ell)).
\]

Consequently, the source term satisfies
\[
F(t)=\big(0,f(\cdot,t),0,0\big)
\in W^{1,1}(0,T;H).
\]

Since $X_0\in D(\A)$ and $\A$ is maximal monotone, Kato's theorem \cite[Theorem 4.1]{s1997} yields a unique absolutely continuous function $X:[0,T]\to H$ satisfying
\begin{equation}
	\begin{cases}
		\displaystyle\frac{d}{dt}X(t)+\A X(t)\ni F(t),
		&\text{for a.e. }t\in(0,T),\\
		X(t)\in D(\A),
		&\text{for every }t\in[0,T],\\
		X(0)=X_0.
	\end{cases}
	\label{eq:abstract_solution}
\end{equation}

Thus, $X$ is the unique strong solution of the abstract problem.

Identifying its components as
\[
X(t)=\big(w(\cdot,t),w_t(\cdot,t),
w(\ell,t),w_t(\ell,t)\big),
\]
we obtain
\[
w\in W^{1,1}(0,T;H^1(0,\ell)),
\qquad
w_t\in W^{1,1}(0,T;L^2(0,\ell)).
\]

Furthermore, since $X(t)\in D(\A)$ for every $t\in[0,T]$, we have
\[
w(\cdot,t)\in H^2(0,\ell),
\qquad
w_t(\cdot,t)\in H^1(0,\ell),
\quad t\in[0,T].
\]

By \eqref{eq:abstract_solution}, $w$ satisfies the transformed system \eqref{eq:target_w_system}.

Finally, we recover a solution of the original closed-loop system \eqref{eq:closedloop} by setting
\begin{equation*}
    y(x,t)=w(x,t)+\chi(x,t).
\end{equation*}
The regularity of $\chi$ then gives
\[
y\in W^{1,1}(0,T;H^1(0,\ell)),
\qquad
y_t\in W^{1,1}(0,T;L^2(0,\ell)),
\]
and, for every $t\in[0,T]$,
\[
y(\cdot,t)\in H^2(0,\ell),
\qquad
y_t(\cdot,t)\in H^1(0,\ell).
\]

This completes the proof of the existence and uniqueness of a strong solution to the original closed-loop system.

\end{proof}

We now consider less regular initial data and disturbances. In this case, the regularity required to apply Kato's theorem \cite[Theorem 4.1]{s1997} directly is not available. We therefore introduce the notion of generalized solution.

\begin{definition}[Generalized solution]
\label{def:generalized_solution}
Let $\A$ be a maximal monotone operator on $H$, let $F\in L^1(0,T;H)$, and let $X_0\in H$. A function $X\in C([0,T];H)$ is called a generalized solution of
\begin{subequations}\label{eq:pvi}
\begin{empheq}[left=\empheqlbrace]{alignat=1}
		& \frac{d}{dt}X(t)+\mathcal{A}X(t)\ni F(t),\quad \text{a.e. }t\in(0,T),\\
		&X(0)=X_0.
\end{empheq}
\end{subequations}

if there exist sequences
$\{F^n\}_{n\in\mathbb N}\subset W^{1,1}(0,T;H)$ and $\{X_0^n\}_{n\in\mathbb N}\subset D(\A)$ such that
\[
    F^n\to F \quad \text{in } L^1(0,T;H),
    \qquad
    X_0^n\to X_0 \quad \text{in } H,
\]

and the corresponding strong solutions $X^n$ satisfy
\[
    X^n\to X \quad \text{in } C([0,T];H).
\]
\end{definition}

\begin{theorem}[Generalized solution]
\label{thm:generalized_solution}
Assume the hypotheses of \Cref{pro:monotonicity_A} and suppose that the disturbance satisfies \eqref{eq:d_bound} and \eqref{eq:d_regularity2}. Let $y_0\in H^1(0,\ell)$, $y_1\in L^2(0,\ell)$, $\eta_0\in\R$ and $X_0:=\big(y_0-\chi(\cdot,0),y_1-\chi_t(\cdot,0),y_0(\ell),\eta_0\big)\in H$. Then, there exists a unique generalized solution of the Cauchy problem \eqref{eq:abstract_cauchy_problem}. Moreover, the corresponding solution $y=y(x,t)$ of the closed-loop system satisfies
\[
y\in C([0,\infty);H^1(0,\ell)),\qquad y_t\in C([0,\infty);L^2(0,\ell)),\qquad y(\ell,\cdot)\in C^{1}([0,\infty)).
\]
\end{theorem}

\begin{proof}
By the density of $D(\A)$ in $H$, we choose a sequence $\{X_0^n\}_{n\in\mathbb N}\subset D(\A)$ such that
\begin{equation}
	X_0^n\longrightarrow X_0
	\qquad\text{in }H.
	\label{eq:initial_data_approximation}
\end{equation}

Moreover, since $W^{3,1}(0,T)$ is dense in $W^{2,1}(0,T)$, we can approximate the disturbance by a sequence $\{d^n\}_{n\in\mathbb N}\subset W^{3,1}(0,T)$ such that
\[
d^n\longrightarrow d
\qquad\text{in }W^{2,1}(0,T).
\]

The approximations can be chosen to preserve the known bound on the disturbance. Consequently, the associated source terms satisfy
\begin{equation}
	F^n\longrightarrow F
	\qquad\text{in }L^1(0,T;H).
	\label{eq:source_approximation}
\end{equation}

For each $n\in\mathbb N$, Kato's theorem \cite[Theorem 4.1]{s1997} provides a strong solution $X^n$ corresponding to the initial data $X_0^n$ and source term $F^n$.

For $n,m\in\mathbb N$, we have
\begin{align*}
	\frac{1}{2}\frac{d}{dt}
	\|X^n(t)-X^m(t)\|_V^2
	={}&
	\langle F^n(t)-F^m(t),X^n(t)-X^m(t)\rangle_V\\
	&-
	\langle \A X^n(t)-\A X^m(t),
	X^n(t)-X^m(t)\rangle_V.
\end{align*}

By the monotonicity of $\A$ and the Cauchy--Schwarz inequality,
\[
\frac{1}{2}\frac{d}{dt} \|X^n(t)-X^m(t)\|_V^2
\leq
\|F^n(t)-F^m(t)\|_V \|X^n(t)-X^m(t)\|_V.
\]

Simplifying and integrating this inequality yields
\begin{equation}
\label{eq:cauchy_gen}
\sup_{t\in[0,T]}\|X^n(t)-X^m(t)\|_V
\leq
\|X_0^n-X_0^m\|_V 
+\int_{0}^{T}\|F^n(t)-F^m(t)\|_{V}dt.
\end{equation}

By \eqref{eq:initial_data_approximation} and \eqref{eq:source_approximation}, it follows that $\{X^n\}_{n\in\mathbb N}$ is a Cauchy sequence in $C([0,T];H)$. Thus, there exists $X\in C([0,T];H)$ such that
\begin{equation}
	X^n\longrightarrow X
	\qquad\text{in }C([0,T];H).
	\label{eq:Xn_convergence}
\end{equation}

By \cref{def:generalized_solution}, $X$ is the generalized solution of \eqref{eq:pvi} with initial data $X_0$ and source term $F$. Applying \eqref{eq:cauchy_gen} to the strong solutions associated with two different approximating sequences of $(X_0,F)$, we obtain that the limit $X$ does not depend on these sequences. Hence, the generalized solution is unique.

We now identify the components of $X$. Since
\[
X^n(t)=
\bigl(w^n(\cdot,t),w_t^n(\cdot,t),
w^n(\ell,t),w_t^n(\ell,t)\bigr),
\]

the convergence in $C([0,T];H)$ gives
\[
X(t)=
\bigl(w(\cdot,t),w_t(\cdot,t),w(\ell,t),\eta(t)\bigr),
\]

where
\[
w\in C([0,T];H^1(0,\ell)),
\qquad
w_t\in C([0,T];L^2(0,\ell)),
\qquad
\eta\in C([0,T]).
\]

The fourth component $\eta$ is not identified with the trace $w_t(\ell,t)$, since the convergence of $w_t^n$ in $L^2(0,\ell)$ does not imply convergence of its boundary traces. Indeed, an $L^2(0,\ell)$ function does not have a well-defined trace at $x=\ell$ in general. Instead, $\eta$ represents the time derivative of the trace of $w$, that is,
\[
\eta(t)=\frac{d}{dt}w(\ell,t).
\]
Since $X^n=(w^n,z^n,\xi^n,\eta^n)$ is a strong solution, we have $z^n=w^n_t$, $\xi^n=w^n(\ell,\cdot)$ and $\eta^n=w^n_t(\ell,\cdot)$. Hence, for every $t\in[0,T]$,
\[w^n(t)=w^n(0)+\int_0^tz^n(s)ds\quad\text{in }L^2(0,\ell),\qquad\xi^n(t)=\xi^n(0)+\int_0^t\eta^n(s)ds.\]
Passing to the limit with \eqref{eq:Xn_convergence}, we obtain the same identities for the limit $X=(w,z,\xi,\eta)$. Moreover, $\xi(t)=w(\ell,t)$ since $X(t)\in H$. Therefore, $w\in C^1([0,T];L^2(0,\ell))$ with $w_t=z$, and $w(\ell,\cdot)\in C^1([0,T])$ with $\frac{d}{dt}w(\ell,t)=\eta(t)$.

We now return to the original variables. For each $n\in\mathbb N$, let $\chi^n$ be the translation function associated with $d^n$, and define
\[
y^n=w^n+\chi^n.
\]

By \eqref{eq:Xn_convergence}, we have
\[
w^n\longrightarrow w
\quad\text{in }C([0,T];H^1(0,\ell)),
\qquad
w_t^n\longrightarrow w_t
\quad\text{in }C([0,T];L^2(0,\ell)).
\]

Moreover, the convergence $d^n\to d$ in $W^{2,1}(0,T)$ and the definition of the translation function imply that
\[
\chi^n\longrightarrow\chi
\quad\text{in }C([0,T];H^1(0,\ell)),
\qquad
\chi_t^n\longrightarrow\chi_t
\quad\text{in }C([0,T];L^2(0,\ell)).
\]

Consequently, setting $y=w+\chi$, we obtain
\begin{equation}
	y^n\longrightarrow y
	\quad\text{in }C([0,T];H^1(0,\ell)),
	\qquad
	y_t^n\longrightarrow y_t
	\quad\text{in }C([0,T];L^2(0,\ell)).
	\label{eq:yn_convergence}
\end{equation}

Therefore, the generalized solution of the transformed problem defines a solution of the original closed-loop system \eqref{eq:closedloop}, with
\[
y\in C([0,T];H^1(0,\ell)),
\qquad
y_t\in C([0,T];L^2(0,\ell)).
\]

Since $\varphi^i(\ell)=0$, $i=1,2$, we have $\chi(\ell,t)=0$ for all $t\geq0$, hence
\[
y(\ell,t)=w(\ell,t),
\qquad
\eta(t)=\frac{d}{dt}y(\ell,t).
\]

\end{proof}


\section{Exponential stability of the closed-loop system}
\label{sec:exponentialdecay}

In this section, we establish the exponential decay of the energy. The proof combines Lyapunov techniques developed in \cite{rao1993decay} and the use of the multivalued sign operator to suppress the effect of the boundary disturbance.


\medskip
\subsection{Exponential stability result with regular data}
\label{subsec:expdecaystrong}

We first consider strong solutions of the closed-loop system \eqref{eq:closedloop}. To prove their exponential stability, we introduce the following Lyapunov functional:
\begin{equation}
	V(t)=E(t)+\varepsilon\rho(t),
	\label{eq:lyapunov}
\end{equation}
where $E$ is the energy defined in \eqref{eq:energy}, and
\begin{equation}
	\rho(t)
	=2\int_0^\ell\phi y_t y_x\,dx
	+R y(0,t)
	\left(
	\int_0^\ell y_t\,dx+M y_t(\ell,t)
	\right).
	\label{eq:rho}
\end{equation}

The following lemma establishes an equivalence between the Lyapunov functional and the energy.

\begin{lemma}
\label{lema:equiv}
Under the assumptions of \Cref{pro:monotonicity_A}, for any $K>1$, there exists $\varepsilon_6>0$ such that, for all $0<\varepsilon\leq\varepsilon_6$, the Lyapunov functional \eqref{eq:lyapunov} satisfies
\begin{equation}
	\frac{1}{\sqrt{K}}V(t)
	\leq E(t)
	\leq \sqrt{K}V(t),
	\qquad t\geq0.
	\label{eq:equiv_lemma}
\end{equation}
\end{lemma}

\begin{proof}
Applying the Cauchy--Schwarz inequality to \eqref{eq:rho}, we obtain
\begin{equation}
	|\rho(t)| \leq C E(t), \quad \forall t \geq 0,
	\label{eq:rho_bound}
\end{equation}
where the constant $C$ is explicitly given by
\begin{equation}
	C := 2 \left\| \frac{\phi}{\sqrt{a}} \right\|_{L^\infty(0,\ell)}
	+ \left( \sqrt{\frac{M}{\alpha}} + \sqrt{\frac{\ell}{\alpha}} \right) R.
	\label{eq:C_constant_def}
\end{equation}

Then, by the definition of $V$ in \eqref{eq:lyapunov} and estimate \eqref{eq:rho_bound}, we obtain
\begin{equation*}
	(1 - \varepsilon C)E(t) \leq V(t) \leq (1 + \varepsilon C)E(t).
\end{equation*}

In particular, if
\begin{equation}
	0 < \varepsilon \leq \widetilde{\varepsilon}
	:= C^{-1}\left(1 - \frac{1}{\sqrt{K}}\right),
	\label{eq:epsilon_cond_lemma}
\end{equation}
then
\begin{equation}
	\frac{1}{\sqrt{K}}E(t) \leq V(t)
	\leq \left(2 - \frac{1}{\sqrt{K}}\right) E(t).
	\label{eq:dem_lemma_336}
\end{equation}
Since 
\[
2 - \frac{1}{\sqrt{K}} \leq \sqrt{K}.
\]
we get \eqref{eq:equiv_lemma}. It remains to verify that the smallness condition on $\varepsilon$ in \eqref{eq:epsilon_cond_lemma} can indeed be satisfied. Substituting the expressions of $C$ and $\alpha$ into the definition of $\widetilde{\varepsilon}$, we obtain that the condition \eqref{eq:epsilon_cond_lemma} is equivalent to
\begin{align}
	2\varepsilon \left\| \frac{\phi}{\sqrt{a}} \right\|_{L^\infty(0,\ell)}
	+ \frac{\sqrt{\varepsilon R}(\sqrt{M} + \sqrt{\ell})}
	{\sqrt{2\left(1 + \frac{\varepsilon\phi(0)}{a(0)}\right)}}
	&\leq 1 - \frac{1}{\sqrt{K}}.
	\label{ec:epsilon_equiv_cond_lemma}
\end{align}

Taking the limit as $\varepsilon \to 0^+$, we find that
\begin{equation*}
	\lim_{\varepsilon \to 0^+}
	\left(
	2\varepsilon \left\| \frac{\phi}{\sqrt{a}} \right\|_{L^\infty(0,\ell)}
	+ \frac{\sqrt{\varepsilon R}(\sqrt{M} + \sqrt{\ell})}
	{\sqrt{2\left(1 + \frac{\varepsilon\phi(0)}{a(0)}\right)}}
	\right) = 0.
\end{equation*}
Hence, there exists $\varepsilon_6 > 0$ such that \eqref{ec:epsilon_equiv_cond_lemma} holds for all $\varepsilon \in (0,\varepsilon_6)$. This ensures that \eqref{eq:epsilon_cond_lemma} is satisfied and completes the proof.
\end{proof}

We are now ready to state the exponential decay result for strong solutions.

\begin{theorem}
\label{thm:expdecaystrong}
Let $K>1$ be given. Under the assumptions of \Cref{thm:strong_solution}, if moreover $\varepsilon<\varepsilon_6$, then the energy of the unique strong solution of \eqref{eq:closedloop} satisfies
\[
E(t)\leq K E(0)e^{-\omega t},
\qquad t\geq0,
\]
where $\omega=\frac{\varepsilon R}{\sqrt{K}}>0$.
\end{theorem}

\begin{proof}
To begin the proof of exponential stability, we decompose the perturbation functional $\rho(t)$ as
\[
\rho(t) = \widetilde{\rho}(t) + \widehat{\rho}(t),
\]
where the two terms are defined by
\begin{equation}
	\widetilde{\rho}(t) = 2 \int_{0}^{\ell} \phi y_t y_x \, dx,
	\label{eq:rho_tilde}
\end{equation}
and
\begin{equation}
	\widehat{\rho}(t) = Ry(0,t)\left( \int_0^{\ell}y_t\,dx + My_t(\ell,t) \right).
	\label{eq:rho_hat}
\end{equation}

\textit{Step 1: Estimate for the derivative of $\widetilde{\rho}(t)$.}

Differentiating \eqref{eq:rho_tilde} with respect to time, we obtain
\begin{equation*}
	\widetilde{\rho}\,'(t)
	= 2 \int_{0}^{\ell} \phi \left(y_{tt}y_x + y_t y_{xt}\right) \, dx.
\end{equation*}

Substituting the equation \eqref{eq:pde_cl} for $y_{tt}$, and integrating the second term by parts, gives
\[
\widetilde{\rho}\,'(t)
= 2 \int_{0}^{\ell} \phi (a y_x)_x y_x \, dx
+ \left[ \phi y_t^2 \right]_{0}^{\ell}
- \int_{0}^{\ell} \phi_x y_t^2 \, dx.
\]

To further simplify the first integral, we expand its integrand as follows:
\begin{equation*}
	\phi (a y_x)_x y_x
	= \phi\left(a_xy_x + ay_{xx} \right)y_x
	= \phi a_xy_x^2 + \phi ay_xy_{xx}
	= \phi a_xy_x^2 + \phi a\,\partial_x\left(\frac{1}{2}y_x^2 \right).
\end{equation*}

Substituting this expression into the previous identity and integrating by parts once again, we arrive at
\begin{equation}
    \widetilde{\rho}\,'(t)
    = 2\int_{0}^{\ell} \left(\phi a_x - \frac{1}{2}(\phi a)_x\right)y_x^2 \, dx
    + \left[ \phi a y_x^2\right]_0^{\ell}
    + \left[ \phi y_t^2 \right]_0^{\ell}
    - \int_{0}^{\ell} \phi_x y_t^2 \, dx.
    \label{eq:rho_tilde_deriv_2}
\end{equation}

We now use the second property in \eqref{eq:phisproperties} to rewrite the coefficient of $y_x^2$ as
\[
\phi a_x - \frac{1}{2}(\phi a)_x
= \phi a_x - \frac{1}{2}\phi_xa - \frac{1}{2}\phi a_x
= -\frac{1}{2}(\phi_x a - \phi a_x)
= -\frac{1}{2}a\left(\frac{\phi}{a}\right)_x a.
\]
Substituting this identity into \eqref{eq:rho_tilde_deriv_2}, we obtain
\begin{equation}
	\widetilde{\rho}\,'(t)
	= - \int_{0}^{\ell} a\left(\frac{\phi}{a}\right)_x a y_x^2 \, dx
	+ \left[ \phi a y_x^2\right]_0^{\ell}
	+ \left[ \phi y_t^2 \right]_0^{\ell}
	- \int_{0}^{\ell} \phi_x y_t^2 \, dx.
	\label{eq:rho_tilde_exact_dynamics}
\end{equation}

By the properties of $\phi$ stated in \eqref{eq:phisproperties}, the terms in \eqref{eq:rho_tilde_exact_dynamics} satisfy
\begin{align*}
	\phi(\ell)(ay_x^2)(\ell,t) = -MR(ay_x^2)(\ell,t) \leq 0,&\quad- \int_{0}^{\ell} a\left(\frac{\phi}{a}\right)_xay_x^2 \, dx \leq - R\int_{0}^{\ell}ay_x^2 \, dx,\\
	\phi(\ell)y_t^2(\ell,t) = -MRy_t^2(\ell,t),&\quad  - \int_{0}^{\ell} \phi_xy_t^2 \, dx \leq - R\int_{0}^{\ell} y_t^2 \, dx.
\end{align*}

Therefore, \eqref{eq:rho_tilde_exact_dynamics} yields
\begin{equation}
	\widetilde{\rho}\,'(t)
	\leq - R\int_{0}^{\ell}ay_x^2 \, dx
	-\phi(0)(ay_x^2)(0,t)
	-MRy_t^2(\ell,t)
	-\phi(0)y_t^2(0,t)
	-R\int_{0}^{\ell} y_t^2 \, dx.
	\label{eq:rho_tilde_final_estimate}
\end{equation}

\textit{Step 2: Estimate for the derivative of $\widehat{\rho}(t)$.}

Next, differentiating $\widehat{\rho}(t)$ and using the PDE \eqref{eq:pde_cl} together with the dynamic boundary condition \eqref{eq:boundary_dyn_cl}, we obtain
\[
\widehat{\rho}\,'(t)
= R y_t(0,t) \left( \int_0^\ell y_t \, dx + M y_t(\ell,t) \right)
- R y(0,t) (a y_x)(0,t).
\]

Applying Young's inequality with $p=q=2$, we get
\begin{equation}
	\widehat{\rho}\,'(t)
	\leq \frac{R}{2} \int_0^{\ell}y_t^2\,dx
	+ \frac{MR}{2}y_t^2(\ell,t)
	+ \frac{R}{2}(\ell+M)y_t^2(0,t)
	- R y(0,t) (a y_x)(0,t).
	\label{eq:rho_hat_final_estimate}
\end{equation}

\textit{Step 3: Differentiation and estimate of the Lyapunov functional.}

Combining \eqref{eq:rho_tilde_final_estimate} and \eqref{eq:rho_hat_final_estimate}, and recalling the definition of $V$, we obtain the following estimate for its time derivative:
\begin{align}
	V'(t) &\leq -\varepsilon R E(t)
	+ \alpha (y y_t)(0,t)
	+ \frac{\varepsilon}{2} R \alpha y^2(0,t)
	- \varepsilon \phi(0) y_t^2(0,t)
	+ \frac{\varepsilon}{2} R (\ell+M) y_t^2(0,t) \nonumber \\
	&\quad + (a y_x)(0,t)
	\big\{ -y_t(0,t) - \varepsilon R y(0,t)
	- \varepsilon \phi(0) y_x(0,t) \big\}.
	\label{eq:V_epsilon_deriv_initial}
\end{align}

We now focus on the last product on the right-hand side of \eqref{eq:V_epsilon_deriv_initial}, namely
\begin{equation}
	(a y_x)(0,t)
	\left\{ -y_t(0,t) - \varepsilon R y(0,t)
	- \varepsilon \phi(0) y_x(0,t) \right\}.
	\label{eq:last_prod}
\end{equation}

Substituting \eqref{eq:control_cond_inclusion} into the first factor $(a y_x)(0,t)$, we can rewrite \eqref{eq:last_prod} as 
\begin{align}
	& -\left( y_t(0,t) + \varepsilon R y(0,t) \right)^2
	- \varepsilon \phi(0)y_x(0,t)
	\left( y_t(0,t) + \varepsilon R y(0,t) \right) \nonumber \\
	& \qquad - \left( D\operatorname{sign}(S(t)) + d(t) \right)
	\big\{ y_t(0,t) + \varepsilon R y(0,t)
	+ \varepsilon \phi(0)y_x(0,t)\big\}.
	\label{eq:cross_prod_step2}
\end{align}

To simplify the second product in \eqref{eq:cross_prod_step2}, we use \eqref{eq:control_cond_inclusion} once more to rewrite
\begin{equation}
	-\varepsilon \phi(0) y_x(0,t)
	\ni -\frac{\varepsilon \phi(0)}{a(0)}
	\left(y_t(0,t) + \varepsilon R y(0,t)\right)
	-\frac{\varepsilon \phi(0)}{a(0)}
	\left( D\operatorname{sign}(S(t)) + d(t) \right).
	\label{eq:yx_rewritten}
\end{equation}

Substituting \eqref{eq:yx_rewritten} into \eqref{eq:cross_prod_step2}, we obtain
\begin{align}
	&(a y_x)(0,t)
	\left\{ -y_t(0,t) - \varepsilon R y(0,t)
	- \varepsilon \phi(0) y_x(0,t) \right\} \nonumber \\[0.5em]
	&\quad \ni
	-\left(1 + \frac{\varepsilon \phi(0)}{a(0)}\right)
	\left\{ y_t^2(0,t) + 2 \varepsilon R (y y_t)(0,t)
	+ (\varepsilon R)^2 y^2(0,t) \right\} \nonumber \\
	&\qquad\quad
	- (D\operatorname{sign}(S(t)) + d(t)) S(t).
	\label{eq:cross_prod_final}
\end{align}

Finally, substituting \eqref{eq:cross_prod_final} into \eqref{eq:V_epsilon_deriv_initial} and collecting the coefficients of $(yy_t)(0,t)$, $y^2(0,t)$, and $y_t^2(0,t)$, we arrive at
\begin{align}
	V'(t) &\leq -\varepsilon R E(t)
	+ \left( \alpha - 2\left(1 + \frac{\varepsilon \phi(0)}{a(0)}\right)
	\varepsilon R \right) (y y_t)(0,t) \nonumber \\[0.5em]
	&\quad + \left( \frac{\varepsilon R \alpha}{2}
	- \left(1 + \frac{\varepsilon \phi(0)}{a(0)}\right)
	(\varepsilon R)^2 \right) y^2(0,t) \nonumber \\[0.5em]
	&\quad + \left( -\varepsilon \phi(0)
	+ \frac{\varepsilon R (\ell+M)}{2}
	- \left(1 + \frac{\varepsilon \phi(0)}{a(0)}\right) \right)
	y_t^2(0,t) \nonumber \\
	&\quad - (D\operatorname{sign}(S(t)) + d(t)) S(t).
	\label{eq:V_deriv_collected}
\end{align}

By our choice of parameters, the mixed term vanishes and the coefficients of the quadratic terms are non-positive. Moreover, using the property of the multivalued sign operator in \eqref{eq:sign_property}, together with the bound on the disturbance, we have
\begin{equation*}
	-(D\operatorname{sign}(S(t)) + d(t)) S(t)
	= -D |S(t)| - d(t) S(t)
	\leq -D |S(t)| + D |S(t)|
	= 0.
\end{equation*}

Since $(y,y_t,y(\ell,\cdot),y_t(\ell,\cdot))\in W^{1,1}(0,T;H)$ for every $T>0$, the function $V$ is absolutely continuous, and \eqref{eq:V_deriv_collected} gives $V'(t)\leq-\varepsilon RE(t)$ for a.e. $t>0$. By \eqref{eq:equiv_lemma}, $E(t)\geq V(t)/\sqrt K$, hence $V'(t)\leq-\frac{\varepsilon R}{\sqrt K}V(t)$ and $V(t)\leq V(0)e^{-\varepsilon Rt/\sqrt K}$. Using \eqref{eq:equiv_lemma} again, we obtain
\[E(t)\leq\sqrt KV(t)\leq\sqrt KV(0)e^{-\varepsilon Rt/\sqrt K}\leq KE(0)e^{-\varepsilon Rt/\sqrt K},\qquad t\geq0.\]
\end{proof}


\medskip
\subsection{Exponential stability result with less regular data}
\label{subsec:expdecaygeneralized}

For a generalized solution, the trace $y_t(\ell,t)$ is not necessarily defined. Therefore, the energy \eqref{eq:energy} cannot be used directly. Instead, we introduce the generalized energy as
    
\begin{equation}
	E_{\mathrm{gen}}[y,\eta](t)
	:=
	\frac{1}{2}
	\left\{
	\int_0^\ell \left( y_t^2(x,t)+a(x)y_x^2(x,t) \right)\,dx
	+\alpha y^2(0,t)
	+M\eta^2(t)
	\right\}.
	\label{eq:generalized_energy}
\end{equation}

where $\eta(t)$ represents the time derivative of the boundary trace $y(\ell,t)$.

The exponential decay estimate also holds for generalized solutions, as stated in the following theorem.

\begin{theorem}
\label{thm:expdecaygeneralized}
Let $K>1$ be given. Under the assumptions of \Cref{thm:generalized_solution}, if moreover $\varepsilon<\varepsilon_6$, then the energy of the unique generalized solution of \eqref{eq:closedloop} satisfies
\[
E_{\mathrm{gen}}[y,\eta](t)\leq K E_{\mathrm{gen}}[y,\eta](0)e^{-\omega t},
\qquad t\geq0,
\]
where $\omega=\frac{\varepsilon R}{\sqrt{K}}>0$.
\end{theorem}

\begin{proof}
	Let $\{y^n\}_{n\in\mathbb N}$ be the sequence of strong solutions converging to the generalized solution $y$ as in \eqref{eq:yn_convergence}. Let $\eta^n$ denote the fourth component of the corresponding strong state $X^n$. Since
	\[
	\eta^n(t)=y_t^n(\ell,t),
	\]
	and \eqref{eq:Xn_convergence}, we have
	\[
	y_t^n(\ell,\cdot)=\eta^n
	\longrightarrow\eta
	\qquad\text{uniformly.}
	\]
	
	Together with \eqref{eq:yn_convergence}, this implies
	\begin{equation}
		E_{\mathrm{gen}}[y^n,\eta^n](t)
		\longrightarrow
		E_{\mathrm{gen}}[y,\eta](t)
		\qquad\text{uniformly.}
		\label{eq:generalized_energy_convergence}
	\end{equation}
	Notice that, for each strong solution,
	\[
	E_{\mathrm{gen}}[y^n,\eta^n](t)=E[y^n](t).
	\]
	
	On the other hand, by \Cref{thm:expdecaystrong},
	\[
	E[y^n](t)
	\leq K E[y^n](0)e^{-\omega t}.
	\]
	
	Passing to the limit as $n\to\infty$ and using \eqref{eq:generalized_energy_convergence}, we obtain
	\[
	E_{\mathrm{gen}}[y,\eta](t)
	\leq K E_{\mathrm{gen}}[y,\eta](0)e^{-\omega t}.
	\]
	This completes the proof.
\end{proof}

\section*{Declarations}

\textbf{Conflict of interest.} The authors declare that they have no conflict of interest.



\bibliography{references}

@article{rao1993decay,
  title={Decay estimates of solutions for a hybrid system of flexible structures},
  author={Rao, B},
  journal={European Journal of Applied Mathematics},
  volume={4},
  number={3},
  pages={303--319},
  year={1993},
  publisher={Cambridge University Press}
}

@article{zgp2025,
	title = {Robust output regulation for multi-dimensional heat equation under boundary control},
	journal = {Automatica},
	volume = {171},
	year = {2025},
	author = {R-X. Zhao and B-Z. Guo and L. Paunonen},
}

@article{hcp2020,
	author={Feng, H. and Xu, C-Z. and Yao, P-F.},
	journal={IEEE Transactions on Automatic Control}, 
	title={Observers and Disturbance Rejection Control for a Heat Equation}, 
	year={2020},
	volume={65},
	number={11},
	pages={4957-4964}
}

@article{lx2017,
    Title={Stabilization of an {E}uler-{B}ernoulli beam with a tip mass under the unknown boundary external disturbances},
    Author={Y. Li and G. Xu},
    Journal={Journal of Systems Science and Complexity},
    Volume={30},
    Number={4},
    Pages={803-817},
    Year={2017}}

@article{jg2015,
	Author = {F.-F. Jin and B.-Z. Guo},
	Journal = {Automatica},
	Pages = {95-102},
	Title = {Lyapunov approach to output feedback stabilization for the {E}uler-{B}ernoulli beam equation with boundary input disturbance},
	Volume = {52},
	Year = {2015}}

@article{gk2014,
	Author = {B.-Z. Guo and W. Kang},
	Journal = {International Journal of Control},
	Number = {5},
	Pages = {925-939},
	Title = {Lyapunov approach to the boundary stabilisation of a beam equation with boundary disturbance},
	Volume = {87},
	Year = {2014}}

@article{gk2012,
	Author = {B.-Z. Guo and W. Kang},
	Journal = {International Journal of Robust and Nonlinear Control},
	Number = {1},
	Pages = {54-69},
	Title = {The {L}yapunov approach to boundary stabilization of an anti-stable one-dimensional wave equation with boundary disturbance},
	Volume = {24},
	Year = {2014}}

@article{fx2015,
	Author = {Q.-H. Fu and G.-Q. Xu},
	Journal = {WSEAS Transactions on Mathematics},
	Pages = {192-201},
	Title = {Exponential stabilization of 1-d wave equation with distributed disturbance},
	Volume = {14},
	Year = {2015}}

@article{mgk2019,
	Author = {S. Misra and G. Gorain and S. Kar},
	Journal = {Applied Mathematics E-Notes},
	Pages = {128-140},
	Title = {Stability of wave equation with a tip mass under unknown boundary external disturbance},
	Volume = {19},
	Year = {2019}}

@inproceedings{gp2020,
    Author = {P. Guzm{\'a}n and C. Prieur},
    Title = {Rapid stabilization of a reaction-diffusion equation with distributed disturbance},
    Booktitle = {59th IEEE Conference on Decision and Control},
    pages = {666--671},
    Year = {2020},
    Address = {Jeju Island, Korea}}

@article{a2023,
	Author = {G. Arias},
	Journal = {System \& Control Letters},
    Pages = {105466},
	Title = {Stabilization of a microbeam model with distributed disturbance},
    Volume = {173},	
    Year = {2023}}

@article{kg2019,
	Author = {W. Kang and B.-Z. Guo},
	Journal = {IFAC Journal of Systems and Control},
	Pages = {Article 100033},
	Title = {Arbitrary decay for boundary stabilization of {S}chr\"odinger equation subject to unknown disturbance by {L}yapunov approach},
	Volume = {7},
	Year = {2019}}

@article{gl2014,
	Author = {B.-Z. Guo and J.-J. Liu},
	Journal = {International Journal of Robust and Nonlinear Control},
	Pages = {2194-2212},
	Title = {Sliding mode control and active disturbance rejection control to the stabilization of one-dimensional {S}chr\"odinger equation subject to boundary control matched disturbance},
	Volume = {24},
    Number = {16},
	Year = {2014}}

@inproceedings{kg2014,
    Author = {W. Kang and B.-Z. Guo},
    Title = {Lyapunov approach to boundary stabilization of an anti-stable heat equation with boundary disturbance},
    Booktitle = {33rd Chinese Control Conference},
    Year = {2014},
    Address = {Nanjing, China}}

@article{gh2023,
	Author = {P. Guzm{\'a}n and E. Hern{\'a}ndez},
	Journal = {Mathematical Methods in the Applied Sciences},
	Pages = {18035-18043},
	Title = {Stabilization of the heat equation with disturbance at the flux boundary condition},
	Volume = {46},
    Number = {17},
	Year = {2023}}

@article{lw2015,
	Author = {J.-J. Liu and J.-M. Wang},
	Journal = {IMA Journal of Mathematical Control and Information},
	Pages = {97-117},
	Title = {Active disturbance rejection control and sliding mode control of one-dimensional unstable heat equation with boundary uncertainties},
	Volume = {32},
    Number = {1},
	Year = {2015}}

@article{gh2025,
author = {P. Guzm{\'a}n and E. Hern{\'a}ndez},
title = {Rapid stabilization of an unstable heat equation with disturbance at the flux boundary condition},
journal = {Systems \& Control Letters},
volume = {196},
year = {2025},
pages = {105973}
}

@article{zj2017,
author = {G. Zheng and J. Li},
title = {Stabilization for the multi-dimensional heat equation with disturbance on the controller},
journal = {Automatica},
volume = {82},
year = {2017}
}

@article{ghp2025,
  title={Rapid stabilization for a wave equation with boundary disturbance},
  author={Guzm{\'a}n, P. and Huerta, A. and Parada, H.},
  journal={arXiv preprint arXiv:2510.04893},
  year={2025}
}

@article{opu2011,
	author={Orlov, Y. and Pisano, A. and Usai, E.},
	journal={IEEE Transactions on Automatic Control}, 
	title={Exponential Stabilization of the Uncertain Wave Equation via Distributed Dynamic Input Extension}, 
	year={2011},
	volume={56},
	number={1},
	pages={212-217},
}

@article{gj2013,
	Author = {B.-Z. Guo and F.-F. Jin},
	Journal = {IEEE Transactions on Automatic Control},
	Pages = {1269-1274},
	Title = {Sliding mode and active disturbance rejection control to stabilization of one-dimensional anti-stable wave equations subject to disturbance in boundary input},
	Volume = {58},
	Number = {5},
	Year = {2013}}

@article{zw2018,
	author = {Zhou, H.-C. and Weiss, G.},
	title = {Output Feedback Exponential Stabilization for One-Dimensional Unstable Wave Equations with Boundary Control Matched Disturbance},
	journal = {SIAM Journal on Control and Optimization},
	volume = {56},
	number = {6},
	pages = {4098-4129},
	year = {2018},
}

@book{b1973,
  author    = {H. Brezis},
  title     = {Op\'erateurs maximaux monotones et semi-groupes de contractions dans les espaces de Hilbert},
  publisher = {North-Holland},
  series    = {Mathematics Studies},
  volume    = {5},
  year      = {1973}
}

@book{b2010,
  author    = {V. Barbu},
  title     = {Nonlinear Differential Equations of Monotone Types in Banach Spaces},
  publisher = {Springer},
  series    = {Springer Monographs in Mathematics},
  year      = {2010}
}

@book{s1997,
  title={Monotone Operators in Banach Space and Nonlinear Partial Differential Equations},
  author={Showalter, R. E.},
  series={Mathematical Surveys and Monographs},
  volume={49},
  year={1997},
  publisher={American Mathematical Society}
}

@book{bre2010,
  author    = {H. Brezis},
  title     = {Functional Analysis, Sobolev Spaces and Partial Differential Equations},
  publisher = {Springer},
  series    = {Universitext},
  year      = {2010}
}

@article{bp1970,
  author  = {H. Brezis and A. Pazy},
  title   = {Accretive sets and differential equations in {B}anach spaces},
  journal = {Israel Journal of Mathematics},
  volume  = {8},
  number  = {4},
  pages   = {367--383},
  year    = {1970},
  doi     = {10.1007/BF02798683}
}

@article{cp1972,
  author  = {M. G. Crandall and A. Pazy},
  title   = {Nonlinear evolution equations in {B}anach spaces},
  journal = {Israel Journal of Mathematics},
  volume  = {11},
  number  = {1},
  pages   = {57--94},
  year    = {1972},
  doi     = {10.1007/BF02761448}
}

@article{ds1973,
  author  = {C. M. Dafermos and M. Slemrod},
  title   = {Asymptotic behavior of nonlinear contraction semigroups},
  journal = {Journal of Functional Analysis},
  volume  = {13},
  number  = {1},
  pages   = {97--106},
  year    = {1973},
  doi     = {10.1016/0022-1236(73)90069-4}
}

@article{ps2010,
  author  = {J. Peypouquet and S. Sorin},
  title   = {Evolution equations for maximal monotone operators:
             Asymptotic analysis in continuous and discrete time},
  journal = {Journal of Convex Analysis},
  volume  = {17},
  number  = {3--4},
  pages   = {1113--1163},
  year    = {2010}
}

@article{dAndreaNovelBoustanyConradRao1994,
  author  = {{d'Andr{\'e}a-Novel}, B. and Boustany, F. and Conrad, F. and Rao, B. P.},
  title   = {Feedback stabilization of a hybrid {PDE}-{ODE} system: application to an overhead crane},
  journal = {Mathematics of Control, Signals, and Systems},
  volume  = {7},
  number  = {1},
  pages   = {1--22},
  year    = {1994},
  doi     = {10.1007/BF01211483}
}

@article{MorgulRaoConrad1994,
  author  = {Morg{\"u}l, {\"O}. and Rao, B. P. and Conrad, F.},
  title   = {On the stabilization of a cable with a tip mass},
  journal = {IEEE Transactions on Automatic Control},
  volume  = {39},
  number  = {10},
  pages   = {2140--2145},
  year    = {1994},
  doi     = {10.1109/9.328811}
}

@article{ConradMifdal1998,
  author  = {Conrad, F. and Mifdal, A.},
  title   = {Strong stability of a model of an overhead crane},
  journal = {Control and Cybernetics},
  volume  = {27},
  number  = {3},
  pages   = {363--374},
  year    = {1998}
}

@article{dAndreaNovelCoron2000,
  author  = {{d'Andr{\'e}a-Novel}, B. and Coron, J.-M.},
  title   = {Exponential stabilization of an overhead crane with flexible cable via a back-stepping approach},
  journal = {Automatica},
  volume  = {36},
  number  = {4},
  pages   = {587--593},
  year    = {2000},
  doi     = {10.1016/S0005-1098(99)00182-X}
}
\bibliographystyle{plain}

\end{document}